\PassOptionsToPackage{prologue,dvipsnames}{xcolor}

\documentclass[11pt]{amsart}

\usepackage[utf8]{inputenc}
\usepackage[active]{srcltx}
\usepackage{fullpage}
\usepackage{amsfonts,enumerate}
\usepackage{comment, enumerate}
\usepackage[mathscr]{euscript}
\usepackage{epsfig}
\usepackage{latexsym}
\usepackage[all]{xy}
\usepackage{amssymb}
\usepackage{amsthm}
\usepackage{amsmath}
\usepackage{amsxtra}
\usepackage{float}
\usepackage{tikz}
\usepackage{tikz-cd}
\usepackage{booktabs}  %
\usepackage{tabularx}
\usepackage[dvipsnames]{xcolor}
\usepackage[backref=page]{hyperref}
\hypersetup{citecolor=MidnightBlue,
	colorlinks=true,
	linkcolor=MidnightBlue,
	urlcolor=MidnightBlue}

\newcommand{\Hpar}[3]{\HGM\bigl((#1),(#2)\,\big|\,#3\bigr)}

.tfm
.tfm

\theoremstyle{plain}
\newtheorem{prop}{Proposition}[section]

\newtheorem{thm}[prop]{Theorem}

\newtheorem{lemma}[prop]{Lemma}

\newtheorem{thmA}{\color{MidnightBlue} Theorem}

\newtheorem{thmB}{\color{MidnightBlue}Theorem}

\newtheorem{thmC}{\color{MidnightBlue} Theorem}

\theoremstyle{definition}
\newtheorem{defi}[prop]{Definition}

\theoremstyle{remark}

\newtheorem{remark}[prop]{Remark}

\numberwithin{table}{section}

\DeclareMathOperator{\den}{den}

\DeclareMathOperator{\Frob}{Frob}

\DeclareMathOperator{\lcm}{lcm}

\DeclareMathOperator{\HT}{HT}

\DeclareMathOperator{\WD}{WD}

\DeclareMathOperator{\Gal}{Gal}

\DeclareMathOperator{\Ind}{Ind}

\DeclareMathOperator{\Image}{Im}

\def\new{\mathrm{new}}

\newcommand{\Pa}{\Gal(F^{\mathrm{ur}}(\theta)/F^{\mathrm{ur}})}
\newcommand{\R}{\mathscr R}
\newcommand{\bfE}{\mathcal E}

\newcommand{\F}{\mathbb F}
\newcommand{\bfC}{\mathcal C}

\newcommand{\J}{\mathcal J}

\newcommand{\Om}{{\mathcal{O}}}

\newcommand{\GL}{{\rm GL}}
\newcommand{\SL}{{\rm SL}}
\newcommand{\PGL}{{\rm PGL}}

\newcommand{\HGM}{\mathcal H}

\newcommand{\mubb}{\mbox{$\raisebox{-0.59ex}
  {$l$}\hspace{-0.18em}\mu\hspace{-0.88em}\raisebox{-0.98ex}{\scalebox{2}
  {$\color{white}.$}}\hspace{-0.416em}\raisebox{+0.88ex}
  {$\color{white}.$}\hspace{0.46em}$}{}}
\newcommand{\hgms}{\HGM((a,b),(c,d)|\z-spec)}
\newcommand{\hgmps}{\HGM((a,b),(c',d')|\z-spec)}
\def\z-spec{t}
\newcommand{\HG}{\mathcal H}
\makeatletter

\newcommand{\verbatimfont}[1]{%
	\renewcommand{\verbatim@font}{\ttfamily #1}%
}
\renewcommand{\verbatim@font}{\ttfamily\small}
\makeatother

\def\ZZ{\mathbb Z}

\def\QQ{\mathbb Q}

\def\AA{\mathbb A}

\def\<#1>{{\left\langle{#1}\right\rangle}}

\def\Z{{\mathbb Z}}             
\def\Q{{\mathbb Q}}             

\def\id#1{{\mathfrak{#1}}}      
\def\normid#1{{\norm{(\id{#1})}}}
\DeclareMathOperator{\norm}{{\mathscr N}}

\DeclareMathOperator{\trace}{{\mathrm{Tr}}}

\newcommand{\Texc}{\mathcal{T}}

\begin{document}

\title[Modularity rank 2 HGM]{On modularity of totally real rank 2 hypergeometric motives and Darmon's program}

\author{Diana Mocanu}
\address{Max Planck Institute for Mathematics, 53111 Bonn}
\email{diana.mocanu97@outlook.com}

\author{Ariel Pacetti}
\address{Center for Research and Development in Mathematics and Applications (CIDMA),
	Department of Mathematics, University of Aveiro, 3810-193 Aveiro, Portugal}
\email{apacetti@ua.pt}

	\author{Lucas Villagra Torcomian}
	\address{Center for Research and Development in Mathematics and Applications (CIDMA),
		Department of Mathematics, University of Aveiro, 3810-193 Aveiro, Portugal}
	\email{lvillagra@ua.pt}


\begin{abstract}
   In the present article, we prove modularity of rank 2 hypergeometric motives defined
  over totally real number fields satisfying a $2$-adic
  condition. Furthermore, we prove that such motives remain modular after
base change to totally real number fields. As an application, we complete the second step of
  Darmon's program on the study of the generalized Fermat equation.

\end{abstract}

\maketitle
\section{Introduction}
\subsection{Langlands program}
The Langlands program consists of a collection of conjectures predicting deep connections between arithmetic objects, such as Galois representations, and automorphic representations of reductive groups. One manifestation of the program for the rank $2$ general linear group $\GL_2$ over a number field $F$ is a correspondence between $2$-dimensional Galois representations of the absolute Galois group $\Gal_F$ and automorphic representations of $\GL_2(\AA_F)$, where $\AA_F$ denotes the ad\`ele ring of $F$.

Two instances for which general results are known are the modularity of rational elliptic curves \cite{Wiles, MR1839918} and Serre's conjecture \cite{MR2551763,MR2551764}, which implies the modularity of rational abelian varieties of $\GL_2$-type. Beyond the case of elliptic curves, however, few other families of motives are known to be modular. Rank~$2$ hypergeometric motives 
form a natural infinite family in which to test these questions, especially due to their amenability to computations (see e.g.\ \cite{MR1366651,MR4442789}).

Langlands functoriality provides a dictionary for translating problems on one side of the correspondence into problems on the other. Perhaps one of its best-known instances is \textit{base change}. Given a finite extension of number fields $E/F$, base change predicts a correspondence taking automorphic representations of $\GL_2(\mathbb{A}_F)$ to automorphic representations of $\GL_2(\mathbb{A}_E)$, corresponding on the Galois side to restriction. To date, the base change problem for non-solvable extensions has been solved only when $F=\Q$ \cite{MR2950769,MR3394612}.

In the present article, we prove modularity and base change for rank
$2$ hypergeometric motives defined over totally real number fields (of
arbitrary degree) for parameters satisfying a $2$-adic condition along
with a condition on the specialization.

\subsection{Rank 2 Hypergeometric motives}
Let $(a,b),(c,d)$ be pairs of  \emph{generic} rational numbers (see Definition \ref{def:genericity}). Let $N$ be their least common denominator and let $t\in\Q\setminus\{0,1\}$. To these data there is attached a rank~$2$ motive $\Hpar{a,b}{c,d}{t}$ over the cyclotomic field  $\Q(\zeta_N)$~\cite{Katz,GPV}. 
The motive can be defined
over a totally real subfield $K$ of $\Q(\zeta_N)$ 
precisely when the parameters $(a,b), (c,d)$ satisfy one of the
following two conditions (see \S 8 of \cite{GPV}):
\begin{enumerate}
\item $a+b$ and $c+d$ are integers\label{item:1},
\item $a+b$, $c-1/2$ and $d$ are integers or $a-1/2$, $b$ and $c+d$ are
  integers\label{item:2}.
\end{enumerate}
Motives in case~(\ref{item:2}) correspond to motives
whose Galois representations have dihedral projective image \cite{MR1579568,PV}, so their modularity follows from Langlands
\cite{MR574808}. In the present article we study modularity of
case~(\ref{item:1}) motives.  In this situation, the motive has (up to a Tate twist) Hodge-Tate weights $\{0,1\}$, so the Langlands
program predicts that its $L$-series coincides with the $L$-series of
a Hilbert newform of parallel weight $2$ over $K$ (i.e.\ it is
modular).

To simplify the statements, let us
start by stating two well-known transformation properties  of the
parameters of a hypergeometric motive (see e.g.\ \cite[Theorem 6.21]{GPV} and \cite[Proposition
  2.11]{GP}, respectively):
\begin{enumerate}     \renewcommand{\labelenumi}{(\Alph{enumi})}
  \renewcommand{\theenumi}{\Alph{enumi}}
  \setcounter{enumi}{18}
\item ({\it Symmetry}) The motives $\hgms$ and $\HGM((-c,-d),(-a,-b)|\z-spec^{-1})$ are isogenous (see Definition~\ref{def:isogenous}).\label{symmetry}
\item ({\it Twisting}) If $\lambda \in \frac{1}{2}+\ZZ$, the motive
  $\HGM((a+\lambda,b+\lambda),(c+\lambda,d+\lambda)|\z-spec)$ is a quadratic
  twist of the motive $\HGM((a,b),(c,d)|\z-spec)$.\label{twisting}
\end{enumerate}
Isogenous motives have isomorphic compatible systems of Galois
representations, and twisting by a quadratic character preserves
modularity. Define the set $\Texc=\{0,1,2,\tfrac12,4,\tfrac14,\tfrac43,\tfrac34\}$.
\vspace{-2mm}
\subsection{Results on the Langlands program}
Using the conventions from the previous subsection, our main results on modularity and base change are the following.
\begin{thmA}[Modularity] \label{thm:thmA}
Let $(a,b),(c,d)$ be generic parameters with $a+b$, $c+d \in \ZZ$, and let $N$ be the least common
  denominator of $a,b,c,d$. Let  $K$ be the field of definition of the motive and let
  $\z-spec \in \Q \setminus \Texc$. Suppose that, up to symmetry
  \eqref{symmetry} and twisting \eqref{twisting}, one of the following
  conditions holds:
  \begin{enumerate}
  \item $v_2(a) \ge -2$ and $c \in \ZZ$,
  \item $v_2(a)\ge -1$, $v_2(c) \ge 0$ and $-t$ or $1-t$ is not a square in $\Q(\zeta_N)$,
  \item $v_2(a) \ge -2$, $v_2(c) \ge 0$ and $1-t$ is not a square in $\Q(\zeta_N)$.
  \end{enumerate}
  Then $\hgms$ is modular over $K$.
\end{thmA}

The hypotheses on the $2$-adic valuations come from the fact that we do not have modular base cases to propagate modularity. A workaround is to use congruences modulo $2$ between hypergeometric motives, but in this case there are no strong enough modularity lifting theorems available.

\begin{thmB}[Base Change]
  Let $L$ be a totally real number field. Under the hypotheses of Theorem~\ref{thm:thmA}, replacing $\Q(\zeta_N)$ in~\textup{(2)--(3)} by $L(\zeta_N)$, the base change of $\Hpar{a,b}{c,d}{t}$ to $K\cdot L$ is modular.
  \label{thm:thmB}
\end{thmB}

\begin{remark}
  The very recent Hexagon article \cite{hexagon} by Le Hung on modularity of elliptic curves over totally
  real number fields
  implies that results similar to Theorem~\ref{thm:thmA} and
  Theorem~\ref{thm:thmB} hold for specializations $\z-spec$ in any totally real
  number field.
\end{remark}

\begin{remark}
  Using the very recent Hexagon article \cite{dembele2026serremodularityrealquadratic} on Serre's conjecture over the real quadratic fields $\Q(\sqrt{2})$ and $\Q(\sqrt{3})$ (assuming the generalized Riemann hypothesis), one can prove similar results  to Theorem~\ref{thm:thmA} and Theorem~\ref{thm:thmB}
   in the cases $v_2(a) \ge -3$ and $v_2(c) \ge -2$ not covered before (see Remark~\ref{rem:proof-Serre-conjecture}).
\end{remark}

\subsection{Darmon's program on the generalized Fermat equation}
Consider the generalized Fermat equation
\begin{equation}
  \label{eq:gen-Fermat}
  x^q + y^p + z^r=0,  
\end{equation}
where $p,q,r \ge 2$ are primes.
A solution $(a,b,c) \in \Z^3$ of~\eqref{eq:gen-Fermat} is called {\it primitive} if $\gcd(a,b,c)=1$ and it is called {\it non-trivial} if $abc \neq 0$. The triple of exponents $(q,p,r)$ is called the {\it signature} of the equation. 

It is well known that the \textit{abc} conjecture implies 
non-existence of non-trivial primitive solutions when the exponents are
sufficiently large (see, e.g., \cite{DarmonGranville}). The Tijdeman--Zagier conjecture
(also known as Beal's Conjecture for its monetary prize
\cite{Beal}) states the non-existence of non-trivial primitive solutions
to (\ref{eq:gen-Fermat}) when $q,p,r>2$.  Wiles' famous proof of
Fermat's Last Theorem  \cite{Wiles}  opened the door to tackling
families of signatures $(q,p,r)$ as in Table~\ref{tab:frey} via the so
called {\it modular method}. This  method can be
summarized in the following few steps:
\begin{enumerate}[(I)]
\item To a solution $(a,b,c)$ of (\ref{eq:gen-Fermat}),
  attach a geometric Galois
  representation \[\rho_{\id{p}}:\Gal_K\to\GL_2(\overline{\Q}_p),\]
  where $K$ is a totally real number field, such that the conductor $\mathfrak n$ of the residual representation
  $\overline{\rho}_\id{p}$ is independent of $(a,b,c)$.
		
\item Prove that $\overline{\rho}_{\id{p}}$ is modular, that is, that there exists a Hilbert newform $g$ such that $\overline{\rho}_{\id{p}} \simeq \overline{\rho}_{g,\id{p}}$.
\item Prove that $\overline{\rho}_{\id{p}}$ is absolutely
  irreducible. Then, by level-lowering results, we conclude that there exists a Hilbert newform $f$ of parallel weight $2$ and level $\mathfrak n$ such that   $\overline{\rho}_{\id{p}}\simeq\overline{\rho}_{f,\id{p}}$.
\item Compute the space $S_2(\mathfrak n)$ of Hilbert cusp forms over $K$ of parallel weight $2$ and level $\mathfrak n$ (which, by Step I, is independent of the solution $(a,b,c)$) and show that
  $\overline{\rho}_\id{p}\not\simeq\overline{\rho}_{f,\id{p}}$ for
  all newforms $f$ in $S_2(\mathfrak n)$.
\end{enumerate}

In the proof of Fermat's Last Theorem and the early generalizations,
the Galois representation in Step I came from a Frey elliptic curve
(see, for example, \cite{DarmonMerel, FreitasStoll, Kraus33p,
  Wiles}). Wiles' contribution relied on carrying out Step II by
proving the modularity of semistable elliptic curves over
$\mathbb{Q}$.

Only a limited number of generalized Fermat equations have Frey
elliptic curves associated to them. Notably, those defined over the
rationals had been identified by Darmon and Granville
(\cite[Proposition 4.2]{DarmonGranville}) and led Darmon to initiate a
systematic framework for studying the so-called \textit{Frey
  representations} (see \cite{Darmon}). This is commonly referred to
as \textit{Darmon's program}, and it has been a very active area of
research; see \cite{BCDF1, BCDF2, ChenKoutsianas}.  Following these
ideas, in \cite{GP} the authors constructed for each prime signature
$(q,p,r)$ (with $q \le r$) moving through a line, a rank $2$
hypergeometric motive whose Galois representation satisfies the
hypotheses in Step I as recalled in Table~\ref{tab:frey}.
\begin{table}[ht]
	\centering
	\renewcommand{\arraystretch}{1.5}
	\begin{tabular}{@{}c@{}c@{\hspace{1.2em}}c@{\hspace{1.2em}}c@{}}
		\toprule
		Case & Line & Signature & Frey motive\\
		\midrule
		(1) & $x_1=x_2=x_3$&$(p,p,p)$ & $\Hpar{\frac12,\frac12}{0,0}{t}$\\
		(2) & $x_1=x_2$, $x_3=r$&$(p,p,r)$ & $\Hpar{\frac1r,-\frac1r}{0,0}{t}$, \quad $\Hpar{\frac1{2r},-\frac1{2r}}{0,0}{t}$\\
		(3) & $x_1=x_3=r$&$(r,p,r)$ & $\Hpar{\frac1{r},-\frac1{r}}{\frac sr,-\frac sr}{t}$, \quad $\Hpar{\frac1{2r},-\frac1{2r}}{\frac sr,-\frac sr}{t}$\\
		(4) & $x_1=2$, $x_3=r$& $(2,p,r)$ & $\Hpar{\frac1r,-\frac1r}{\frac14,-\frac14}{t}$\\		(5) & $x_1=q$, $x_3=r$&$(q,p,r)$ & $\Hpar{\frac1r,-\frac1r}{\frac1q,-\frac1q}{t}$, \quad $\Hpar{\frac1{2r},-\frac1{2r}}{\frac1q,-\frac1q}{t}$\\

		\bottomrule
	\end{tabular}
	\medskip
	\caption{Frey hypergeometric motives in Darmon's program.}\label{tab:frey}
\end{table}

The lack of modularity results beyond elliptic
curves once again leaves a gap to be filled in Step II. In analogy
with the role played by Wiles' results in the modular method, we can prove the following result.

\begin{thmC}
For every signature $(q,p,r)$, at least one of the Frey motives in Table~\ref{tab:frey} is modular. Furthermore, for cases in line~\textup{(2)} and~\textup{(5)} of Table~\ref{tab:frey} both Frey motives are.
\label{thm:thmC}
\end{thmC}

In cases where the modularity of the Frey representations was known, these representations arose either from elliptic curves (e.g.\ line (1); see Table~\ref{table:ell-curve}) or from the Jacobians of hyperelliptic curves whose associated Galois representations are congruent to those attached to elliptic curves (e.g.\ line (4)). Hence modularity can be deduced more directly.

In \cite[Appendix A]{GP}, it is shown that the motives appearing in
line (2) correspond to Darmon's hyperelliptic curves $C_r^+(t)$ and
$C_r^-(t)$ in \cite[Equations (4)--(3)]{Darmon}, respectively. The
modularity of the Jacobian of $C_r^-(t)$ was established in
\cite[Theorem 4.7]{BCDF1}, whereas that of the Jacobian of $C_r^+(t)$
was known only when $r\mid ab$; our result removes this
condition. Moreover, our theorem covers all cases in line
(5), for which no hyperelliptic curve is
known.
 
 \begin{remark}
	 We note that Theorem~\ref{thm:thmC} also applies to the generalized Fermat equation with coefficients
	\[
	Ax^q+By^p+Cz^r=0,
	\]
	except a finite number of cases for both the coefficients and the specialization. For the reader's convenience, we formulated a clean statement in the classical case $A=B=C=1$.
 \end{remark}

\subsection{Methodology}
Let us say a few words on the proof of Theorem~\ref{thm:thmA}.  In
\cite{MR1709312}, Darmon proved modularity of rank 2 hypergeometric
motives over totally real number fields via an inductive argument on
the projective order $N$ of the Frey representation attached to a
hypergeometric motive. While doing so, he assumed strong modularity
lifting results for representations that are residually reducible
(whose veracity is still unknown). Our proof relies on the rich
theory of congruences among hypergeometric motives, but to avoid reducible representations we use a so-called \emph{good dihedral prime} as in
\cite{MR2551763,MR2551764} (see also \cite{MR4630566}). Instead of
reducing the value $N$ at all steps, we start by increasing it by
adding an auxiliary prime $p$ (not dividing $N$).

The prime $p$ is \emph{added} to the motive conductor simply by adding
$1/p^ k$ to $c$ and subtracting $1/p^k$  from $d$ for an appropriate choice of $k$ (see \eqref{eq:kpt}). 
The new motive is now defined over a larger totally real number field $K$. If $\id{p}$ is a prime ideal of $K$ dividing $p$, the motive has
dihedral type at $\id{p}$ (Theorem~\ref{thm:local}) obtained as the induction from a quadratic extension of a character whose restriction to wild inertia has order~$p$. If $c \in \ZZ$ the quadratic extension is ramified, otherwise it is unramified.

The extra prime $p$ in the conductor allows us to link, via a chain of congruences, our original
motive to a rational rank $2$ hypergeometric motive (as listed in
Table~\ref{table:ell-curve}). All such motives are modular, since they
come from rational elliptic curves, and their modularity
\emph{propagates} through the chain of congruences.

A similar idea proves Theorem~\ref{thm:thmB}, using the fact that
rational elliptic curves are not only modular, but they also satisfy
base change (by Dieulefait's results \cite{MR2950769,MR3394612}).
Theorem~\ref{thm:thmC} is almost a direct application of
Theorem~\ref{thm:thmA} together with a technical variant of it (Theorem~\ref{thm:auxiliary-mod}).

\subsection*{Organization of the paper} Section~\ref{sec:Galois} is a
short recapitulation of results on Galois representations needed to
prove our main results. Section~\ref{section:HGM} contains the basic
properties of rank $2$ hypergeometric motives. In Section~\ref{sec:types} we prove the local type
description at the auxiliary prime $p$ stated before. The results apply to general parameters, but we do not have enough base cases to prove a full version of Theorem~\ref{thm:thmA}. To prove the local type description, we
need to study the local type of the hyperelliptic curves studied in \cite{TTV} and \cite{Darmon} when $N$ is a prime power, and we do so using cluster pictures (introduced in \cite{MR4566695}). Section~\ref{section:proofs} contains the
proofs of Theorems~\ref{thm:thmA}, \ref{thm:thmB} and \ref{thm:thmC}. 

\subsection*{Acknowledgments} The first author completed this work at the Max Planck Institute for Mathematics in Bonn and appreciates its hospitality and financial support. The second author is supported by  CIDMA (\url{https://ror.org/05pm2mw36}) under the Portuguese Foundation for Science and Technology (FCT, \url{https://ror.org/00snfqn58}), Grants UID/04106/2025 (\url{https://doi.org/10.54499/UID/04106/2025}) and UID/PRR/04106/2025 (\url{https://doi.org/10.54499/UID/PRR/04106/2025}).
The third author is supported by the European Union's Horizon Europe research and innovation programme under the Marie Sk\l odowska-Curie grant agreement No.\ 101270191.

\subsection*{AI Disclosure} A first version of this article was
written without any AI assistance. While checking that draft with
Claude Fable 5.2, a technical mistake was found, and it suggested to us a
repair by computing the reduction type not only of the motive
$\HGM((\frac{1}{p},-\frac{1}{p}),(0,0)|\z-spec)$ but also of its
analogues for higher powers $p^k$, as in
\S\ref{section:local-type}. The description of the local type in that
section for $k>1$ was obtained with Claude's assistance, as were some
of the arguments in the proof of Theorem~\ref{thm:auxiliary-mod}. Lastly, we used Claude for proofreading and correcting typos. The authors take full responsibility for the contents of this article.
\subsection*{Notation} Throughout this paper, we use the following notation. 
\begin{itemize}
\item By $\Texc$ we denote the set $\{0,1,2,\tfrac12,4,\tfrac14,\tfrac43,\tfrac34\}$.
	\item Given any field $K$, we denote by $\Gal_K$ its absolute Galois group. Moreover, if $K$ is a local field, we denote by $K^{\mathrm{ur}}$ the maximal
unramified extension of $K$.
	\item If $F$ is a CM field, we denote by $F^+$ its maximal totally real subfield. For example if 
    $N$ is a positive integer and $\zeta_N\in \overline{\Q}$ is a primitive  $N$-th  root of unity, then $\Q(\zeta_N)^+=\Q(\zeta_N+\zeta_N^{-1})$.
    \item If $K$ is a number field and $\id{p}$ is a prime ideal of its ring of integers, we denote by $K_{\id{p}}$ the completion of $K$ at $\id{p}$.
    \item For a local field $F$ we denote by 
     $I_{F}$ the inertia subgroup of $\Gal_{F}$, and by $I_F^w$ the wild inertia subgroup.
\end{itemize}

\section{Galois representations}
\label{sec:Galois}
The present section contains the
results on Galois representations that are needed to prove Theorem~\ref{thm:thmA}.
Recall the following definition (see \cite{MR2551764} and
\cite[\S 5.1]{MR3152941}). 

\begin{defi} \label{def:compatible}
Let $K$ be a number field. A rank $2$ \emph{strongly
    compatible system} of Galois representations $\R$ of $\Gal_K$
  defined over $E$ is a $5$-tuple
\[
\R=(E,S,\{Q_{\id{p}}(x)\},\{\rho_\lambda\},\{H_\tau\}),
\]
where
\begin{enumerate}
\item $E$ is a number field.
\item $S$ is a finite set of primes of $K$.
\item  For each prime ideal $\id{p} \not \in S$, $Q_{\id{p}}(x)$ is a degree
  $2$ monic polynomial in $E[x]$.
\item For each prime $\lambda$ of $E$ dividing a rational prime $\ell$, the representation
\[
\rho_\lambda:\Gal_K \to \GL_2(E_\lambda),
\]
is a continuous semi-simple representation such that:
\begin{itemize}
\item If $\id{p} \not \in S$ and $\id{p} \nmid \ell$, then
  $\rho_\lambda$ is unramified at $\id{p}$ and
  $\rho_\lambda(\Frob_{\id{p}})$ has characteristic polynomial
  $Q_{\id{p}}(x)$.
\item If $\id{p} \mid \ell$, then $\rho_\lambda|_{\Gal_{K_{\id{p}}}}$ is de Rham and in the case $\id{p} \notin S$, crystalline.
\end{itemize}
\item For $\tau:K \hookrightarrow \overline{E}$, $H_\tau$ is a set of two distinct
  integers such that for any $\overline{E} \hookrightarrow
  \overline{E}_\lambda$ over $E$, we have that
  $\HT_\tau(\rho_\lambda)=H_\tau$.
\item For each finite place $\id{p}$ of $K$ there exists a Weil--Deligne
  representation $\WD_{\id{p}}(\R)$ of $W_{K_{\id{p}}}$ over $\overline{E}$
  such that for each place $\lambda$ of $E$ and every $E$-linear embedding
  $\iota:\overline{E} \hookrightarrow \overline{E}_\lambda$, the pushforward
  $\iota\WD_{\id{p}}(\R) \simeq
  \WD(\rho_\lambda|_{\Gal_{K_{\id{p}}}})^{\Frob\text{-ss}}$.
\end{enumerate}
\end{defi}

\begin{defi}
  A strongly compatible system of Galois representations
  $\{\rho_\lambda\}$ of $\Gal_K$ is called \emph{dihedral} if there exists a
  quadratic extension $L/K$ such that for all prime ideals $\lambda$,
  $\rho_\lambda$ is the induction of a $\lambda$-adic character
  $\kappa_\lambda$ of $\Gal_L$.
  \label{def:dihedral}
\end{defi}
All dihedral systems with Hodge-Tate weights $\{0,1\}$ over a totally
real field $K$ are modular. Indeed, in this case $L/K$ is a CM
extension, the characters $\kappa_\lambda$ are attached to an
algebraic Hecke character $\psi$ of $L$ (see
\cite[III-13]{SerreAbelian}), and by \cite[Proposition 12.1]{JL} there is a cuspidal automorphic
representation of $\GL_2(\AA_K)$ whose $L$-series matches the
$L$-series of $\psi$. 
\begin{thm}
  \label{thm:large-image}
  Let $K$ be a totally real number field and
   $E$ be a number field and let
  $\{\rho_{\lambda}:\Gal_K \to \GL_2(E_\lambda)\}$ be a an irreducible and totally odd non-dihedral
  strongly compatible system of Galois representations with
 all Hodge-Tate weights $\{0,1\}$. Then there exists a
  bound $B$ such that if $\lambda$ is a prime ideal of $E$ of norm
  greater than $B$, dividing a rational prime $\ell$, then $\Image\overline{\rho}_{\lambda}$ contains a subgroup conjugate to
  $\SL_2(\F_\ell)$.
\end{thm}

\begin{proof}
See \cite[Proposition 4.6]{Rayuela}.
\end{proof}

The key result to propagate modularity between two congruent hypergeometric
motives is the following.

\begin{thm}
  \label{thm:MLT1}
  Let $\ell$ be an odd prime and let $K$ be a totally real number field.
  Let
  \[
    \rho:\Gal_K \to \GL_2(\overline{\Q_\ell})
  \]
  be a totally odd continuous Galois representation. Suppose that
  \begin{enumerate}
  \item $\det(\rho) = \chi_\ell$ (the cyclotomic character),
  \item For all $v \mid \ell$, the restriction $\rho_v:=\rho|_{D_v}$ is
    potentially semistable with Hodge-Tate weights $\{0,1\}$ for all
    $K_v \hookrightarrow \overline{\Q_\ell}$,
  \item The residual representation $\overline{\rho}$ is absolutely irreducible when restricted
    to $\Gal_{K(\zeta_\ell)}$,
  \item $\overline{\rho}$ is modular.
  \end{enumerate}
  Then $\rho$ is modular.
\end{thm}
\begin{proof}
  See \cite{MR2600871} for the potentially Barsotti-Tate case and
  \cite[Theorem 3.2.2]{MR3294620} for the general one. Note that in
  these references, if the projective image of $\overline{\rho}$ is
  isomorphic to $\PGL_2(\F_5)$ the extra hypothesis $[K(\zeta_5):K]=4$
  is imposed.  As explained in page 6 of \cite{MR3359051}, when $\ell=5$,
  if the residual determinant of the Galois representation matches the
  reduction of the cyclotomic character, such
  hypothesis can be removed.
\end{proof}

\section{Rank \texorpdfstring{$2$}{2} Hypergeometric Motives}
\label{section:HGM}
A rank $2$ hypergeometric motive is determined by two pairs $(a,b), (c,d)$ of rational numbers.
\begin{defi}\label{def:genericity}
  The parameters $(a,b),(c,d)$ are called \emph{generic} if
  \begin{equation}
    a-c, a-d, b-c, b-d \not \in \ZZ.
\end{equation}
\end{defi}
In the present article we restrict to generic parameters (the
non-generic ones are related to Eisenstein series).  As stated in the
introduction, for generic parameters $(a,b),(c,d)$ and for any
specialization $\z-spec \in \Q \setminus \{0,1\}$, there exists a rank
$2$ motive $\hgms$ defined over $F=\Q(\zeta_N)$, for $N$ the least
common denominator of the parameters (see \cite{MR1366651} and
\cite[Definitions 2.5, 4.1]{GPV}).  The motive is invariant under
translation of the parameters by integers, so we can think of the
values $a,b,c,d$ as elements in $\Q/\Z$.  The main properties
satisfied by $\hgms$ are described in \cite[Corollary 6.14]{GPV}.

Define the group
\begin{equation}
  \label{eq:1}
  H:=\{i \in (\Z/N\Z)^\times \; : \; \{ia,ib\} = \{a,b\} \text{ and }\{ic,id\}=\{c,d\}\}.
\end{equation}
Let $K:=F^H$ (identifying $H$ with a subgroup of $\Gal(F/\Q)$ in the
canonical way). It is expected that the motive $\hgms$ can be defined
over $K$. This is consistent with cases~\eqref{item:1} and
~\eqref{item:2} in the introduction, describing when $-1$ belongs to $H$.

Assume from now on that we are in case~\eqref{item:1}, i.e.\ that $a+b$ and
$c+d$ are integers. 
\begin{thm}
  \label{thm:galois-reps}
  Let $(a,b),(c,d)$ be generic parameters with $a+b$ and $c+d$
  integers. Let $\z-spec \in \Q\setminus\{0,1\}$. Then the strongly
  compatible system of Galois representations of the motive $\hgms$
  extends to $\Gal_K$. That is,   there exists a number field $E$ (the
  coefficient field) and, for each prime ideal $\id{p}$ of $E$, a Galois
  representation
  \[
    \rho_{\id{p}}:\Gal_K \to \GL_2(E_{\id{p}})
    \]
    attached to $\hgms$,
    so that $\{\rho_{\id{p}}\}_{\id{p}}$ is a
    strongly compatible system of Galois representations with Hodge-Tate
    weights $\{0,1\}$ and determinant the cyclotomic
    character. 
\end{thm}
\begin{proof}
  Suppose first that
  $N=\lcm\{\den(d-b),\den(b-c),\den(a-d)\}$, where $\den(w)$ denotes
  the denominator of a rational number $w$.
  Then $E=K$ and the
  result follows from \cite[Theorem 7.2]{GPV}. Otherwise, by
  \cite[Theorem 7.7]{GPV} there exists a number field $E$ (an
  extension of $F$ of degree at most $2$) such that for each prime
  ideal $\id{p}$ of $E$ the Galois representation attached to $\hgms$
  extends to $\Gal_K$. The proof of Corollary 7.8 of \textit{loc.\ cit.} implies that the extension
  $F/K$ is quadratic, so the extension is unique up to a quadratic
  twist.   Once an extension has been chosen for one prime ideal, the extensions at all other prime ideals can be chosen compatibly with it.
\end{proof}
\begin{remark}
 In fact, there exists a motive defined over $K$ that gives rise to the strongly compatible system, which we also denote by $\hgms$. However, for our purposes, it will suffice to work with the compatible system itself.
\label{rem:motive-def}
\end{remark}

To ease notation, when the
parameters are not important, we will use the notation $\HGM$ to
denote a hypergeometric motive.

\begin{defi}
  Let $\HGM_1$ and $\HGM_2$ be two hypergeometric motives defined over
  a number field $K$. We say that $\HGM_1$ is \textit{isogenous} to $\HGM_2$
  (denoted $\HGM_1 \simeq \HGM_2$) if their strongly compatible
  systems of Galois representations are isomorphic.
\label{def:isogenous}
\end{defi}
\begin{defi}
  Let $\HGM_1$ and $\HGM_2$ be hypergeometric motives defined over a
  number field $K$. Let $\id{q}$ be a prime ideal in their coefficient
  field. The motives $\HGM_1$ and $\HGM_2$ are \textit{congruent}
  modulo $\id{q}$ (denoted $\HGM_1\equiv \HGM_2 \pmod {\id{q}}$) if
  the semisimplifications of their residual Galois representations
  modulo $\id{q}$ are isomorphic.
\end{defi}
We now present an important instance of congruences between hypergeometric
motives. Let $p$ be a prime number. For $a,b$ rational numbers, denote
by $a\sim_p b$ the relation defined by the condition that the
denominator of $a-b$ is a power of $p$. We extend this relation to
vectors component-wise.

\begin{thm}
  \label{thm:congruences}
  Let $(a,b),(c,d)$ and $(a',b'),(c',d')$ be generic pairs of rational
  numbers such that $(a,b) \sim_p (a',b')$ and $(c,d) \sim_p (c',d')$
  for some prime $p$. Let $K$ denote the field of definition of the
  motive $\hgms$ and let $K'$ be the field of definition of $\HGM((a',b'),(c',d')|t)$.
  Then, up to a quadratic twist, over $K\cdot K'$
  \[
    \hgms \equiv \HGM((a',b'),(c',d')|t) \pmod{\id{p}}
    \]
    for $\id{p}$ any prime ideal dividing $p$ in a common field of
    coefficients.
\end{thm}
\begin{proof}
  Let $N$ denote the least common denominator of the parameters
  $a,b,c,d$ and $N'$ be the one for $a',b',c',d'$. In \cite[Theorem
  9.3]{GPV} the result is proved by considering the motives over
  $\Q(\zeta_N,\zeta_{N'})$. The result follows from the fact that the
  extension $\Q(\zeta_N,\zeta_{N'})/K\cdot K'$ is abelian of exponent
  $2$.
\end{proof}

A complete list of rational rank $2$ hypergeometric motives  (up to \eqref{symmetry} and \eqref{twisting}) is given
in Table~\ref{table:ell-curve}; the table also includes the rational
elliptic curve matching the hypergeometric motive (see \cite{Cohen} or \cite[Table 1.1]{GP}).

\begin{table}[h]
\begin{tabular}{|c|l||c|l|}
  \hline
Parameters & Curve & Parameters & Curve\\
\hline
\hline
$(1/3,-1/3),(0,0)$ &$y^2+xy+\frac{t}{27}y=x^3$ &  $(1/2,1/2),(0,0)$ &$y^2=x(x-1)(1-tx)$  \\
$(1/6,-1/6),(0,0)$ &$y^2+xy=x^3-\frac{t}{432}$ & $(1/4,-1/4),(1/3,-1/3)$&$y^2=x^3-\frac{12}{t}x-\frac{16}{t^2}$\\
$(1/4,-1/4),(0,0)$ &$y^2+xy=x^3+\frac{t}{64}x$ & $(1/6,-1/6),(1/3,-1/3)$ &$y^2=x^3-3t^3x+t^4(t+1)$ \\
\hline
\end{tabular}
\vspace{2mm}
\caption{Table of rational rank $2$ hypergeometric motives.}
\label{table:ell-curve}
\end{table}
\section{Local types of hypergeometric motives}
\label{sec:types}
Let $\z-spec \in \Q \setminus\{0,1\}$ and define
$\Delta:=t^{-1}(t^{-1}-1)$ and $L=\Q(\sqrt{\Delta})=\Q(\sqrt{1-t})$. Fix a square root
$\sqrt{\Delta}\in\overline{\Q}$, let $\sqrt{1-t}:=t\sqrt{\Delta}$, and set
\begin{equation}\label{eq:alpha}
 \alpha:=1-2\z-spec^{-1}-2\sqrt{\Delta}=\frac{\sqrt{1-\z-spec}+1}{\sqrt{1-\z-spec}-1}.
\end{equation}
Then $\alpha+\alpha^{-1}=2-\frac{4}{t}$. If $1-t$ is not a rational square, the
non-trivial automorphism of $L$ sends $\alpha$ to $\alpha^{-1}$.

\begin{remark}
  \label{rem:root-unity}
  There are finitely many roots of unity lying in a quadratic
  field. It is easy to verify that $\alpha$ is a root of unity
  precisely for the values $\z-spec\in\{2,4,\frac{4}{3}\}$.
\end{remark}

Let $p\ge 5$ be a prime number satisfying $v_p(\z-spec(\z-spec-1))=0$,
so $p$ is unramified in $L$.  Let $\id{p}$ be a prime
ideal of $L$ dividing $p$ and let $\normid{p}$ denote its
norm. The element $\alpha$ is a root of $x^2-(2-\frac{4}{t})x+1$,
whose coefficients are $p$-integral, so $\alpha$ is a unit at
$\id{p}$. Furthermore, $\alpha^2\not\equiv 1\pmod{\id{p}}$. Otherwise
$\alpha \equiv \pm1 \pmod{\id{p}}$, so $\trace(\alpha)=2-\frac{4}{t}\equiv\pm2 \pmod{\id{p}}$, which contradicts $v_p(t(t-1))=0$.

Assume from now on that $\z-spec\notin\{2,4,\frac{4}{3}\}$ (see Remark~\ref{rem:root-unity}), and define
\begin{equation}\label{eq:kpt}
 k=k(p,t):=v_{\id{p}}\big(\alpha^{\normid{p}-1}-1\big)\ \in\ \Z_{\ge 1}.
\end{equation}
The condition that $ \alpha$ is not a root of unity ensures that $\alpha^{\normid{p}-1}-1$ is not zero.
The integer $k$ does not depend on the choice of $\id{p}$ nor on the
choice of $\sqrt{1-t}$, since different choices replace $\alpha$ by
$\alpha^{\pm1}$ and $v_{\id{p}}(\alpha)=0$.
\begin{remark}
When $k>1$ the prime ideal $\id{p}$ is called a
Wieferich prime in base $\alpha$, and when $k=1$ we say that $\id{p}$ is non-Wieferich in base $\alpha$. Heuristically, Wieferich primes are very sparse, so
one expects $k=1$ for almost all primes. However, it is not known
unconditionally that a given base has infinitely many non-Wieferich
primes. This is known under the $abc$ conjecture: see
\cite{MR961918} for rational bases, \cite{GravesMurty} for primes in
arithmetic progressions, and \cite{MR5032931} for integral bases in
number fields.  
\end{remark}
We will see in
Lemma~\ref{lemma:units} that $k$ is characterized by the property that
$\alpha$ is a $p^{k-1}$-th power, but not a $p^{k}$-th power, in the
completion of $L$ at $\id{p}$. 

\medskip
Let $\mubb_{p^k}\subset\overline{\Q_p}$ be the group of
$p^k$-th roots of unity. Fix a generator $\zeta_{p^k}$, and put
\begin{equation*}
\label{eq:F-defi}
F:=\Q_p(\zeta_{p^k}),\qquad F^+:=\Q_p(\zeta_{p^k}+\zeta_{p^k}^{-1}),\qquad
 F':=F(\sqrt{1-t}).
\end{equation*}
The extension $F/F^+$ is quadratic and ramified, while the extension
$F'/F$ is trivial if $1-t$ is a square in $\Q_p$ and the unramified
quadratic extension otherwise. Define the following two characters
\begin{equation}
  \label{eq:characters}
 \varepsilon_F: \Gal_{F^+}\to\{\pm1\},\qquad
 \varepsilon_t: \Gal_{\Q_p}\to\{\pm1\}
\end{equation}
corresponding to the quadratic extension $F/F^+$ and
$\Q_p(\sqrt{1-t})/\Q_p$, respectively. Thus
$\sigma(\zeta)=\zeta^{\varepsilon_F(\sigma)}$ for $\zeta\in\mubb_{p^k}$ and
$\sigma(\sqrt{1-t})=\varepsilon_t(\sigma)\sqrt{1-t}$. The character
$\varepsilon_F$ is ramified, while $\varepsilon_t$ is unramified, and it is
trivial precisely when $F'=F$.

\vspace{5pt}

The goal of this section is to prove Theorem~\ref{thm:local}, which will play a key role in the proof of Theorem~\ref{thm:thmA} and Theorem~\ref{thm:thmB}. 
\begin{thm}\label{thm:local}
  Let $\z-spec\in\QQ\setminus\{0,1,2,4,\frac{4}{3}\}$.  Let $a,c$ be
  two rational numbers with least common denominator $m$. Let
  $p \ge 5$ be a prime number such that $p\nmid m$
  and $v_p(t(t-1))=0$.
   Let $k=k(p,t)$ be as before. To ease notation,
  define
\[
 \HGM_{a,c}:=\HGM((a,-a),
 (\tfrac{1}{p^k}+c,-\tfrac{1}{p^k}-c)|\z-spec).
\]
Let $n$ be a positive integer satisfying that $m\mid n$ and $p\nmid n$. Let $M$ be a subfield of $\Q(\zeta_{np^k})$ containing the field of definition of
$\HGM_{a,c}$.  Let $\id{P}$ be a prime ideal of $M$ dividing $p$ and
let $M_{\id{P}}$ be the completion of $M$ at $\id{P}$. Then
$F^+\subset M_{\id{P}}\subset F^{\mathrm{ur}}$. Suppose that the
character $\varepsilon_F\varepsilon_t$ is non-trivial on
$\Gal_{M_{\id{P}}}$, and let $M'$ be the corresponding quadratic
extension of $M_{\id{P}}$. Then:
\begin{enumerate}
\item The local type of $\HGM_{a,c}$ at $\id{P}$ is dihedral, obtained
  as the induction of a character of the Weil group of $M'$ whose
  restriction to $I_F^w$ has order $p$.
\item For every prime ideal $\lambda$ of the coefficient field of
  $\HGM_{a,c}$ not dividing $p$, the residual representation of
  $\HGM_{a,c}$ modulo $\lambda$ is absolutely irreducible when
  restricted to a decomposition group of $\Gal_M$ at $\id{P}$.
\end{enumerate}
\end{thm}
\begin{remark}
\label{rem:conditions}
The condition  $\varepsilon_F\varepsilon_t$ being non-trivial on $\Gal_{M_\id{P}}$ is satisfied in the
following two cases:
\begin{enumerate}
  \renewcommand{\labelenumi}{(\alph{enumi})}
  \renewcommand{\theenumi}{\alph{enumi}}
\item $c \in \ZZ$ and $M \subset \Q(\zeta_n)\cdot \Q(\zeta_{p^k})^+$. In
  this case the extension $M'/M_{\id{P}}$ is ramified.\label{thm:local-a}
\item $M_{\id{P}}=F$ and $p$ is inert in $\Q(\sqrt{1-t})$. In this
  case $M'=F'=F(\sqrt{1-t})$, the unramified quadratic extension of
  $F$.\label{thm:local-b}
\end{enumerate}
  The reason is that in case \eqref{thm:local-a}, $M_{\id{P}}$ is an unramified extension
  of $F^+$, so $\Gal_{M_{\id{P}}}$ contains the inertia subgroup
  $I_{F^+}$, which contains an element $h$ with $\varepsilon_F(h)=-1$
  and $\varepsilon_t(h)=1$, because $\varepsilon_F$ is ramified while
  $\varepsilon_t$ is unramified. In case \eqref{thm:local-b}, the
  character $\varepsilon_F$ is trivial on $\Gal_F$, while
  $\varepsilon_t$ is non-trivial on $\Gal_F$ because $p$ is inert in
  $\Q(\sqrt{1-t})$ and $F/\Q_p$ is totally ramified. 
\end{remark}

In order to prove Theorem~\ref{thm:local}, we need to study the local types of certain hypergeometric motives admitting hyperelliptic realizations. To this end, we will use the machinery of cluster pictures (as developed in \cite{MR4566695}) to analyze their local behaviour.

\subsection{Hyperelliptic curves of level $p^k$}\label{subsec:curves}
Let $g(x)$ denote the minimal
polynomial of $-\zeta_p-\zeta_p^{-1}$ and let $f_1(x)$ be the
polynomial
\[
  f_1(x)=xg(x^2-2).
\]
\begin{lemma}
  \label{lemma:Dickson}
  The polynomial $f_1(x)$ is the $p$-th Dickson polynomial, i.e.\ it
  satisfies the relation
  \[
    f_1(x+x^{-1})=x^{p}+x^{-p}.
    \]
\end{lemma}
\begin{proof}
  From \cite[p.\ 11]{Darmon} (see also \cite{TTV}) we have the
  identity $f_1(x)+2=(x+2)g(x)^2$ which implies that the roots of
  $x^{2p}+1$ are roots of $x^pf_1(x+x^{-1})$. Since both polynomials
  have the same degree and are monic, the result follows.
\end{proof}
For $k \ge 2$, define the polynomials $f_{k}$ recursively by
\begin{equation*}\label{eq:fpk}
 f_{k}(x)=f_1\circ f_{{k-1}}(x).
\end{equation*}
Then $f_{k}$ is the unique polynomial satisfying
\begin{equation}\label{eq:dickson}
  f_{k}(x+x^{-1})=x^{p^k}+x^{-p^k}.
\end{equation}
It is a monic polynomial of degree $p^k$ which is odd and has integral
coefficients.
\begin{remark}
  \label{remark:relation} If $g_k(x)$ denotes the minimal polynomial
  of $-\zeta_{p^k}-\zeta_{p^k}^{-1}$, then the same proof as for
  Lemma~\ref{lemma:Dickson} gives the relation
  \begin{equation*}
    \label{eq:relation}
    f_k(x)=x\prod_{j=1}^kg_j(x^2-2).
  \end{equation*}
\end{remark}
Consider the hyperelliptic curve 
\begin{align*}
  \bfC_{k,t}&:\quad y^2=(x+2)F_{k,t}(x),\label{eq:Darmon-hyper1}
\end{align*}
where the polynomial $F_{k,t}$ is given by 
\begin{align*}
  F_{k,t}(x)=f_{k}(x)+2-\frac{4}{t}.
\end{align*}
The curve $\bfC_{k,t}$ has genus $\frac{p^k-1}{2}$. Note that when $k=1$,
$\bfC_{1,t}=C_p^+(t^{-1}),$ where $C_p^{+}$ is the hyperelliptic curve
of \cite[Equation (4)]{Darmon}.

For $k\ge 2$, there is a morphism $\bfC_{k,t}
\to \bfC_{k-1,t}$ defined by $(x,y) \to (f_1(x),g(x)y)$
(the map has a better description when considering the superelliptic
model of the curves as in \cite[Appendix A]{GP}). Let $\J_{k,t}$
denote the Jacobian of the curve $\bfC_{k,t}$. Then the previous map
induces a morphism with finite kernel
\begin{equation}
  \label{eq:iso}
\iota:\J_{k-1,t} \to \J_{k,t}.  
\end{equation}
We denote by $\J^{\new}_{k,t}:=\J_{k,t}/\iota(\J_{k-1,t})$  (if $k=1$ then $\J^{\new}_{1,t}=\J_{1,t}$). It is an abelian variety over $\Q$ of dimension $\phi(p^{k})/{2}$, where $\phi$ is Euler's totient function.

\subsection{Cluster pictures}\label{subsec:clusters}
Let $\theta\in\overline{\Q_p}$ be such that $\theta^{p^k}=\alpha$.
Let $\id{p}$ be a prime ideal of $L$ dividing $p$ and let $L_{\id{p}}$
denote the completion of $L$ at $\id{p}$.

\begin{lemma}\label{lemma:units}
The number $\alpha$ is a $p^{k-1}$-th power in $L_{\id{p}}$ but not a $p^k$-th power.
\end{lemma}
\begin{proof}
  Recall that $L_{\id{p}}/\Q_p$ is unramified. Let $\Om_{\id{p}}$
  denote its ring of integers and let $U_{\id{p}}^{(i)}:=1+p^i\Om_{\id{p}}$ be the filtration on its units.  To ease notation, let $q=\normid{p}$ so
  that \[ \mathcal{O}_{\id{p}}^\times=\mubb_{q-1}\times U_{\id{p}}^{(1)}.
  \]
  Thus, every $x\in \mathcal{O}_{\id{p}}^\times$ can be written as
  $x=\tau y$, with $\tau$ a $(q-1)$-th root of unity.  Raising to the
  $p$-th power is bijective on $\mubb_{q-1}$ and maps $U_{\id{p}}^{(i)}$
  isomorphically onto $U_{\id{p}}^{(i+1)}$ for all $i\ge 1$. Hence $\tau y$
  is a $p^j$-th power in $L_{\id{p}}$ if and only if $y\in U_{\id{p}}^{(j+1)}$.

  Since $\alpha \in \Om_{\id{p}}^\times$, write $\alpha=\tau y$. Then
  $\tau^{q-1}=1$, so $\alpha^{q-1}=y^{q-1}$. Since $q-1$ is prime to
  $p$, raising to the power $q-1$ preserves each set
  $U^{(i)}_{{\id{p}}}\setminus U^{(i+1)}_{{\id{p}}}$. By definition (see
  \eqref{eq:kpt}) $y^{q-1}=\alpha^{q-1} \in U_{\id{p}}^{(k)}\setminus
  U^{(k+1)}_{{\id{p}}}$. Therefore $\alpha$ is a $p^{k-1}$-th power,
  but not a $p^k$-th power in $L_{\id{p}}$.
\end{proof}

Lemma~\ref{lemma:units} implies that we may choose $\theta$ so that $\theta^p \in L_{\id{p}}$ (but $\theta \notin L_{\id{p}}$). We fix this choice throughout the rest of the section.
We denote by $v$ the valuation on $\overline{\Q_p}$ normalized by $v(p)=1$.

\begin{lemma}\label{lemma:roots}
  The roots of $F_{k,t}(x)$ are
  \[
  x_\zeta:=-\big(\theta\zeta+(\theta\zeta)^{-1}\big),\text{ where } \zeta\in\mubb_{p^k}.
  \]
  If $\zeta,\zeta'\in\mubb_{p^k}$ and $\zeta'\zeta^{-1}$ has order $p^j$ with $j\ge 1$, then
  \[
  v(x_\zeta-x_{\zeta'})=\frac{1}{p^{j-1}(p-1)}.
  \]
  Moreover, $v(x_\zeta+2)=0$ for all $\zeta\in\mubb_{p^k}$.
\end{lemma}
\begin{proof}
  From \eqref{eq:dickson}, and using that $f_{k}$ is odd,
  $f_{k}(x_\zeta)=-(\alpha+\alpha^{-1})=-(2-\frac{4}{t})$, so
  $x_\zeta$ is a root of $F_{k,t}(x)$. To prove the second statement,
  \[
  x_\zeta-x_{\zeta'}=-\theta(\zeta-\zeta')\big(1-(\theta^2\zeta\zeta')^{-1}\big).
  \]
  Let $u:=\theta^2\zeta\zeta'$ so that $u^{p^k}=\alpha^2$. Recall that
  $\alpha^2\not\equiv 1\pmod{\id{p}}$, so
  $v(u^{p^k}-1)=v(u-1)=v(\alpha^2-1)=0$.
  Therefore,
  \[v(x_\zeta-x_{\zeta'})=v(\zeta-\zeta')=v(1-\zeta'\zeta^{-1})=\frac{1}{p^{j-1}(p-1)}.\]
  In particular, the ${p^k}$ roots $x_\zeta$ are all different, so they are
  all the roots of $F_{k,t}(x)$.
  Finally, $x_\zeta+2=-(\theta\zeta-1)^2(\theta\zeta)^{-1}$ is a unit, using the
  same argument as above.
\end{proof}

We follow the notation of \cite[\S 1]{MR4566695}. Recall that a
\emph{cluster} is a non-empty subset of the set of roots cut out by a
disc, and that a cluster is \emph{proper} if it has more than one
element. Let
\[
  \mathcal R:=\{-2\} \cup \{x_\zeta \; : \; \zeta \in \mubb_{p^k}\}
\]
be the set of roots of the polynomial defining $\bfC_{k,t}$.

\begin{lemma}\label{lemma:clusters}
  For $1\le j\le k$ and $\zeta\in\mubb_{p^k}$ consider the set
  \[
  \id{s}_{j,\zeta}:=\{x_{\zeta\eta}\;:\;\eta\in\mubb_{p^j}\}.
  \]
  Then over $F^+$:
  \begin{itemize}
  \item The proper clusters of $\mathcal R$ are the sets
    $\id{s}_{j,\zeta}$, together with $\mathcal R$ itself.
\item The children of $\id{s}_{j,\zeta}$ are the clusters $\id{s}_{j-1,\zeta\eta}$ with
  $\eta\in\mubb_{p^j}$ if $j\ge2$, and singletons if $j=1$.
  \item   The cluster
    $\id{s}_{j,\zeta}$ has $p^j$ elements and depth $\frac{p^{k-j}}{2}$.
  \item All the clusters
  different from $\mathcal R$ are odd, no cluster is \"ubereven, and
  the principal clusters are precisely the sets $\id{s}_{j,\zeta}$.
  \end{itemize}
\end{lemma}
\begin{proof}
  By Lemma~\ref{lemma:roots}, the distance between two roots $x_\zeta$
  and $x_{\zeta'}$ depends only on the order $p^j$ of
  $\zeta'\zeta^{-1}$, and it is a decreasing function of $j$. Hence
  the clusters contained in $\id{s}_{k,1}$ are the sets
  $\id{s}_{j,\zeta}$ and the singletons. The claim on the cluster
  picture follows from the fact that
  $\mathcal R=\id{s}_{k,1}\cup\{-2\}$ and $v(x_\zeta+2)=0$ for all
  $\zeta\in\mubb_{p^k}$.

  The depth of
  $\id{s}_{j,\zeta}$ is $\frac{1}{p^{j-1}(p-1)}\cdot\frac{p^{k-1}(p-1)}{2}$
  (the second factor being the ramification index of $F^+/\Q_p$) as claimed. The last statement follows from the
  definitions (see \cite[Definition 1.5]{MR4566695}): the cluster
  $\mathcal R$ is not principal because it is even and has exactly two
  children.
\end{proof}

\subsection{Reduction type and inertia action}
\label{section:local-type}
Let $\Q_p^{\mathrm{ur}}$ denote the maximal unramified extension of
$\Q_p$, so that $F^{\mathrm{ur}}=\Q_p^{\mathrm{ur}}(\zeta_{p^k})$. Let
$I_F^{w}$ denote the wild inertia subgroup of $\Gal_F$.
\begin{lemma}\label{lemma:kummer} Let $\varepsilon_F$ and $\varepsilon_t$ be as in \eqref{eq:characters}.
  The following two statements hold.
  \begin{enumerate}
  \item The map $\psi:\sigma\mapsto \sigma(\theta)/\theta$ is an
    isomorphism between
    $\Pa$ and
    $\mubb_p$. Moreover, the restriction map $I_F^w\to\Pa$ is surjective.
  \item The extension $F^{\mathrm{ur}}(\theta)/\Q_p$ is Galois, and
    for all $\sigma\in \Pa$ and
    $\tau\in\Gal(F^{\mathrm{ur}}(\theta)/F^+)$ we have 
    \begin{equation}
      \label{eq:dihedral}
  \tau\sigma\tau^{-1}=\sigma^{\varepsilon_F(\tau)\varepsilon_t(\tau)}.      
    \end{equation}
  \end{enumerate}
\end{lemma}
\begin{proof}
  By construction $\theta^p \in L_{\id{p}}\subset \Q_p^{\text{ur}}$
  but $\theta \not \in L_{\id{p}}$ so
  $\theta \not \in \Q_p^{\text{ur}}$ (because the unit filtration is compatible with unramified extensions). Since
  $F^{\text{ur}}=\Q_p^{\text{ur}}(\zeta_{p^k})$, if $\theta$ belonged
  to $F^{\mathrm{ur}}$, then $\Q_p^{\mathrm{ur}}(\theta)$ would be a
  subextension of the abelian extension
  $F^{\mathrm{ur}}/\Q_p^{\mathrm{ur}}$, hence it would be Galois over
  $\Q_p^{\mathrm{ur}}$. Since $\theta^p \in \Q_p^{\text{ur}}$,
  $\Q_p^{\text{ur}}(\theta)$ must contain the $p$-th roots of unity,
  which cannot occur (since $\Q_p^{\text{ur}}(\theta)/\Q_p^{\text{ur}}$
  has degree $p$). Therefore $F^{\mathrm{ur}}(\theta)/F^{\mathrm{ur}}$
  is a totally ramified Kummer extension of degree $p$.  The map
  $\sigma\mapsto \sigma(\theta)/\theta$ is an injective morphism from
  $\Pa$ to $\mubb_p$, hence an
  isomorphism. The group $I_F/I_F^w$ has no quotient of order $p$, so $I_F^w$ surjects onto $\Pa$.

  The field $F^{\mathrm{ur}}(\theta)$ is generated over
  $\Q_p^{\mathrm{ur}}$ by the roots of
  $x^{2p^k}-(2-\frac{4}{t})x^{p^k}+1=(x^{p^k}-\alpha)(x^{p^k}-\alpha^{-1})$,
  hence it is Galois over $\Q_p$. Let
  $\sigma\in \Pa$ and
  $\tau\in\Gal(F^{\mathrm{ur}}(\theta)/F^+)$. Since
  $\tau\sigma\tau^{-1} \in \Pa$ it is
  enough to prove that
  $\psi(\tau\sigma\tau^{-1})=\psi(\sigma)^{\varepsilon_F(\tau)\varepsilon_t(\tau)}$.
  
Since $\tau^{-1}(\alpha)=\alpha^{\varepsilon_t(\tau)}$, we have
  $\tau^{-1}(\theta)=\xi\theta^{\varepsilon_t(\tau)}$ for some
  $\xi\in\mubb_{p^k}$.
As $\sigma$ acts trivially on $\mubb_{p^k}$ and $\tau$ acts on
  $\mubb_p$ by $\zeta\mapsto\zeta^{\varepsilon_F(\tau)}$, we get
  \[
  \tau\sigma\tau^{-1}(\theta)=\tau\Big(\Big(\frac{\sigma(\theta)}{\theta}\Big)^{\varepsilon_t(\tau)}\tau^{-1}(\theta)\Big)=\Big(\frac{\sigma(\theta)}{\theta}\Big)^{\varepsilon_F(\tau)\varepsilon_t(\tau)}\theta,
\]
so  $\psi(\tau\sigma\tau^{-1})=\psi(\sigma)^{\varepsilon_F(\tau)\varepsilon_t(\tau)}$.
\end{proof}
The cluster picture determines the reduction type of $\J_{k,t}$ and the action of the wild inertia subgroup on its Tate module.

\begin{lemma}\label{prop:pot-good-red}
  Let $p\ge 5$ and $\z-spec\in\Q\setminus\{0,1,2,4,\frac{4}{3}\}$ such
  that $v_p(\z-spec(\z-spec-1))=0$. Let $\ell \neq p$ be a prime number. Then
  \begin{enumerate}
  \item The wild inertia subgroup $I_F^w$ acts on the Tate module  $V_\ell(\J_{k,t})$
    through the quotient $\Pa$. Moreover,
    $V_\ell(\J_{k,t})\otimes\overline{\Q_\ell}$ is isomorphic as $\overline{\Q_\ell}[I_F^w]$-modules to the
    direct sum of $p^{k-1}-1$ copies of the trivial representation and
    $p^{k-1}$ copies of each non-trivial character of this Galois group.
  \item The subspace of $V_\ell(\J_{k,t})$ fixed by $I_F^w$ is the
    image of $V_\ell(\J_{{k-1},t})$ under $\iota$ (see
      \eqref{eq:iso}). In particular, $I_F^w$ acts on
    $V_\ell(\J^{\new}_{k,t})$ through $\Pa$, without non-zero
    fixed vectors.
  \end{enumerate}
\end{lemma}
\begin{proof}
  Consider $\bfC_{k,t}$ over $F$.  By Lemma~\ref{lemma:clusters} the
  principal clusters are the sets $\id{s}_{j,\zeta}$ and all the clusters
  different from $\mathcal R$ are odd,
  so $\J_{k,t}$ has potentially good reduction by
  \cite[Theorem~1.9(6)]{MR4566695}. 
In particular, there is no toric part.
  Since all the principal clusters are odd, none of them is \"ubereven and
  the characters $\varepsilon_{\id{s}}$ of \cite[Definition~1.13]{MR4566695}
  vanish. Moreover, all their children are odd. Then
  \cite[Theorem~1.20]{MR4566695} implies that the dual of
$V_\ell(\J_{k,t})\otimes\overline{\Q_\ell}$ is isomorphic, as a
  representation of $\Gal_F$, to its abelian part given by
\[
\big(V_\ell(\J_{k,t})\otimes\overline{\Q_\ell}\big)^* \simeq \bigoplus_{\id{s}}\Ind_{G_{\id{s}}}^{\Gal_F}H_{\id{s}},
\]
where $\id{s}$ runs over a set of representatives of the orbits of
$\Gal_F$ on the set of principal clusters, $G_{\id{s}}$ is the
stabilizer of $\id{s}$, and $H_{\id{s}}$ is a representation of
$G_{\id{s}}$ with the following property: if $I_{\id{s}}$ denotes the
inertia subgroup of $G_{\id{s}}$ and $\widetilde{\id{s}}$ denotes the
set of children of $\id{s}$, then
\[
H_{\id{s}}|_{I_{\id{s}}}\oplus\gamma_{\id{s}}\simeq\gamma_{\id{s}}\otimes\overline{\Q_\ell}[\widetilde{\id{s}}]
\]
for a character $\gamma_{\id{s}}$ of $I_{\id{s}}$ of order prime to
$p$. Let $\mathscr C$ be the set of principal clusters and let
$\mathscr C'$ be the set of all their children. The characters
$\gamma_{\id{s}}$ are trivial on $I_F^w$, so Mackey's formula~\cite[\S 7.3, Proposition 22]{MR0450380} gives an
isomorphism of representations of $I_F^w$
\[
\big(V_\ell(\J_{k,t})\otimes\overline{\Q_\ell}\big)^*\oplus\overline{\Q_\ell}[\mathscr C]\simeq\overline{\Q_\ell}[\mathscr C'].
\]
By Lemma~\ref{lemma:clusters}, $\mathscr C'$ consists of the clusters
$\id{s}_{j,\zeta}$ with $j<k$ and of the singletons $\{x\}$ with
$x\in\id{s}_{k,1}$, while $\mathscr C$ consists of the clusters
$\id{s}_{j,\zeta}$ with $j<k$ and of $\id{s}_{k,1}$, which is fixed by
$I_F^w$. Hence
\[
\big(V_\ell(\J_{k,t})\otimes\overline{\Q_\ell}\big)^*\oplus\overline{\Q_\ell}\simeq\overline{\Q_\ell}[\id{s}_{k,1}].
\]
By Lemma~\ref{lemma:roots} and Lemma~\ref{lemma:kummer}~(1), an element
$\sigma\in I_F^w$ maps $x_\zeta$ to $x_{\zeta\eta}$ with
$\eta=\sigma(\theta)/\theta \in \mubb_p $. Then $I_F^w$ acts on $\id{s}_{k,1}$ through
$\Pa$, and all the orbits
have $p$ elements and are given by
\[O_\zeta = \{x_{\zeta\eta} : \eta \in \mubb_p\}, \qquad \zeta \in \mubb_{p^k}/\mubb_p.\]
Since $\Pa$ acts freely and transitively on each orbit $O_\zeta$, we have that \[\overline{\Q_\ell}[O_\zeta]\simeq \overline{\Q_\ell}[\Pa] \simeq \overline{\Q_\ell} \oplus \bigoplus_{\chi \neq \mathbf{1}} \chi,\] 
where $\chi$ are the non-trivial characters of $\Pa$.
As there are $p^{k-1}$ orbits, 
the statement follows.

Let $k\ge2$. By Lemma~\ref{lemma:roots} (applied with $k-1$ in place
of $k$, and with $\theta^p$ in place of $\theta$), the roots of the
polynomial defining $\bfC_{{k-1},t}$ belong to
$\Q_p^{\mathrm{ur}}(\theta^p,\zeta_{p^k})$, which equals
$F^{\mathrm{ur}}$. Then $I_F^w$ acts trivially on these roots, and the
argument above (with $k-1$ in place of $k$) proves that $I_F^w$ acts
trivially on $V_\ell(\J_{{k-1},t})$. The morphism
$\J_{{k-1},t}\to\J_{k,t}$ is defined over $\Q$ and has finite
kernel, so the image of $V_\ell(\J_{{k-1},t})$ is fixed by $I_F^w$ and
has dimension $p^{k-1}-1$. By the first statement of this lemma, this is the
dimension of the subspace fixed by $I_F^w$.
\end{proof}

\begin{defi}\label{defi:q-frac}
For $w$ a rational number and $q$ a prime number, let
$\langle w \rangle_q$ denote a rational number (unique up to
translation by an integer) satisfying
\[
  v_q(\langle w \rangle_q)\ge 0 \qquad \text{ and }\qquad w - \langle w\rangle_q = \frac{u}{q^j},
\]
for $u \in \ZZ$ and
$j \in \Z_{\ge 0}$. In particular, $w \sim_q \langle w\rangle_q$.
\end{defi}

\begin{lemma}
  \label{lemma:wild-inertia}
  Let $\z-spec$, $a$, $c$, $m$, $p$, $k$ and $\HGM_{a,c}$ be as in
  Theorem~\ref{thm:local}, and let $\id{P}$ be a prime ideal of
  $\Q(\zeta_{mp^k})$ dividing $p$. Then $I_F^w$ acts on the local type
  at $\id{P}$ of the base extension of $\HGM_{a,c}$ to
  $\Q(\zeta_{mp^k})$ through its quotient $\Pa$, as
  $\psi\oplus\psi^{-1}$ for a non-trivial character $\psi$.
\end{lemma}
\begin{proof}
   The proof is by induction on the number of prime divisors
    of $m$.
  Suppose first that $m=1$, so that $\HGM_{a,c}$ is the motive
  $\HGM_0:=\HGM((0,0),(\frac{1}{p^k},-\frac{1}{p^k})|\z-spec)$. By
  \eqref{symmetry}, $\HGM_0$ is isogenous to a quadratic twist of
  $\HGM((\frac{1}{p^k},-\frac{1}{p^k}),(0,0)|\z-spec^{-1})$. By
  Remark~\ref{remark:relation} and \cite[Theorem A.4]{GP} (applied to
  the odd integer $p^k$) the latter motive is, up to a quadratic
  twist, isomorphic to a rank 2 motive appearing in $\mathcal{J}^{\rm new}_{k,t}$.

\vspace{2pt}

The completion of $\Q(\zeta_{p^k})$ at $\id{P}$ is $F$, whose
wild inertia subgroup is $I_F^w$. Let $\{\rho_\lambda\}$ be the
strongly compatible system of $2$-dimensional Galois representations
attached to $\HGM_0$ and fix $\lambda\nmid p$. By the previous
discussion, up to a quadratic twist,
$\rho_\lambda\otimes\overline{\Q_\ell}$ is isomorphic to a subquotient
of $V_\ell(\J^{\new}_{k,t})\otimes\overline{\Q_\ell}$. By
Lemma~\ref{prop:pot-good-red}, $I_F^w$ acts on $\rho_\lambda$ through
$\Pa$, as a direct sum of two non-trivial characters $\psi_1, \psi_2$
of order $p$ (note that this property is invariant under quadratic
twists). Since $\det\rho_\lambda$ is the cyclotomic character, which
is unramified at $p$, then $\psi_1 =\psi_2^{-1}$.

Suppose now that $m>1$ and let $q$ be a prime number dividing $m$ (so
$q\neq p$). Set $m'=mq^{-v_q(m)}$, a multiple of the  least common
denominator of $\<a>_q$  and $\<c>_q$, and let $\id{P}':=\id{P}\cap\Q(\zeta_{m'p^k})$.
The completions of $\Q(\zeta_{m'p^k})$ at $\id{P}'$ and of
$\Q(\zeta_{mp^k})$ at $\id{P}$ are unramified extensions of $F$. Hence the
local type at $\id{P}'$ of the base extension of  $\HGM_{\<a>_q,\<c>_q}$ to
$\Q(\zeta_{m'p^k})$ and the local type at $\id{P}$ of its base extension
to $\Q(\zeta_{mp^k})$ have the same restriction to $I_F^w$. By the
inductive hypothesis, $I_F^w$ acts on them through
$\Gal(F^{\mathrm{ur}}(\theta)/F^{\mathrm{ur}})$, as $\psi\oplus\psi^{-1}$
for a non-trivial character $\psi$.

Since $(a,-a)\sim_q(\<a>_q,-\<a>_q)$ and
$(\frac{1}{p^k}+c,-\frac{1}{p^k}-c)\sim_q(\frac{1}{p^k}+\<c>_q,-\frac{1}{p^k}-\<c>_q)$, Theorem~\ref{thm:congruences}
implies that over $\Q(\zeta_{mp^k})$ the motives $\HGM_{a,c}$ and
$\HGM_{\<a>_q,\<c>_q}$ are congruent (up to a quadratic twist) modulo any prime
ideal dividing $q$. Fix such a prime ideal, and let $\rho$ and $\rho'$ be
the corresponding Galois representations of $\HGM_{a,c}$ and $\HGM_{\<a>_q,\<c>_q}$,
restricted to $I_F^w$. Since $I_F^w$ is a pro-$p$ group and $q\neq p$,
both $\rho$ and $\rho'$ factor through a finite quotient $G$ of $I_F^w$,
which is a $p$-group. Quadratic characters are trivial on $I_F^w$, because
$p$ is odd, so the reductions of $\rho$ and $\rho'$, which are semisimple
because $q$ does not divide the order of $G$, are isomorphic. Therefore
$\rho\simeq\rho'$ by \cite[\S 15.5]{MR0450380}, which proves the lemma.
\end{proof}
\subsection{Proof of Theorem~\ref{thm:local}}
  The denominator of $c+\frac{1}{p^k}$ is divisible by $p^k$, so by
  \eqref{eq:1} the elements of the group $H$ attached to $\HGM_{a,c}$
  are congruent to $\pm 1$ modulo $p^k$. Hence the field of definition
  of $\HGM_{a,c}$ contains $\Q(\zeta_{p^k})^+$, and
  $F^+\subset M_{\id{P}}$. On the other hand,
  $M_{\id{P}} \subset \Q_p(\zeta_{np^k})\subset F^{\mathrm{ur}}$ because
  $p\nmid n$. In particular $I_F^w \subset \Gal_{M_{\id{P}}}$.

  Let $\lambda\nmid p$ be a prime ideal of the coefficient field and
  let $\rho$ be the restriction to $\Gal_{M_{\id{P}}}$ of the
  $\lambda$-adic representation attached to $\HGM_{a,c}$. By
  Lemma~\ref{lemma:wild-inertia}, $I_F^w$ acts on $\rho$ through its
  quotient $\Pa$, as $\psi\oplus\psi^{-1}$ for a non-trivial character
  $\psi$, which has order $p$ by Lemma~\ref{lemma:kummer}. Since $p$
  is odd, we have that $\psi\neq \psi^{-1}$. Let $L_1$ and $L_2$ be
  the two lines where wild inertia acts like $\psi$ and $\psi^{-1}$
  respectively (note that they are the only lines stable under $I_F^w$). By hypothesis there exists
  $\tau \in \Gal_{M_{\id{P}}}$ such that $\varepsilon_F(\tau)\varepsilon_t(\tau)=-1$. If $v \in L_1$, by (\ref{eq:dihedral})
  for all $\sigma \in I_F^w$
  \[
    \rho(\sigma)\rho(\tau)v=\rho(\tau)\rho(\tau^{-1}\sigma\tau)(v)=\psi(\sigma)^{\varepsilon_F(\tau)\varepsilon_t(\tau)}\rho(\tau)v=\psi(\sigma)^{-1}\rho(\tau)v,
  \]
  so $\rho(\tau)$  sends $L_1$ to $L_2$. Hence $\rho$ is irreducible, the stabilizer of $L_1$ is
  $\Gal_{M'}$, and $\rho$ is induced from the character of $\Gal_{M'}$
  acting on $L_1$, whose restriction to $I_F^w$ is $\psi$. This proves
  (1). Since $\lambda \nmid p$, the reduction of $\psi$ modulo
  $\lambda$ still has order $p$, so the same argument applies to the
  reduction of $\rho$, which proves (2).\qed
\section{Proof of main theorems}
\label{section:proofs}
\begin{thmA}[Modularity] 
Let $(a,b),(c,d)$ be generic parameters with $a+b$, $c+d \in \ZZ$, and let $N$ be the the least common
  denominator of $a,b,c,d$. Let  $K$ be the field of definition of the motive and let
  $\z-spec \in \Q \setminus \Texc$. Suppose that, up to symmetry
  \eqref{symmetry} and twisting \eqref{twisting}, one of the following
  conditions holds:
  \begin{enumerate}
  \item $v_2(a) \ge -2$ and $c \in \ZZ$,
  \item $v_2(a)\ge -1$, $v_2(c) \ge 0$ and $-t$ or $1-t$ is not a square in $\Q(\zeta_N)$,
  \item $v_2(a) \ge -2$, $v_2(c) \ge 0$ and $1-t$ is not a square in $\Q(\zeta_N)$.
  \end{enumerate}
  Then $\hgms$ is modular over $K$.
\end{thmA}

\begin{proof} Let $(a,b),(c,d)$ and
  $\z-spec$ be rational values satisfying the hypotheses of the
  theorem. We first note that the transformations \eqref{symmetry} and \eqref{twisting}
  preserve modularity and do not change the field $\Q(\zeta_N)$.
  Let
  \[
    \{\rho_\lambda : \Gal_K \to \GL_2(E_\lambda)\}_\lambda
  \]
  denote the strongly compatible system of Galois representations
  of the motive $\hgms$ given by 
  Theorem~\ref{thm:galois-reps}. If the system is
  dihedral (see Definition~\ref{def:dihedral}), it is modular (as it corresponds to a motive with complex
  multiplication). Assume then that it is not dihedral and let $B_1$
  (depending on $a,b,c,d,\z-spec$) be the bound of
  Theorem~\ref{thm:large-image}. 
  
  \textbf{Case I:} Suppose that $v_2(a)\ge 0$ so $2\nmid N$ and recall that $v_2(c)\ge 0$. Let
  $\bfE$ denote the rational elliptic curve matching the motive
  $\HG((1/3,-1/3),(0,0)|\z-spec)$ (first row of
  Table~\ref{table:ell-curve} specialized at $\z-spec$). We claim that
  there exists a bound $B_2$ so that if $p>B_2$ then for any positive
  integer $k$ the residual representation $\overline{\rho}_{\bfE,p}$
  restricted to $\Gal_{\Q(\zeta_{p^k})}$ is absolutely irreducible. If
  $\bfE$ does not have complex multiplication, then the result follows
  from Serre's open image theorem \cite{MR387283} (it implies the
  existence of a bound $B_2$ such that for all prime numbers $p>B_2$
  the image of the residual representation $\overline{\rho}_{\bfE,p}$
  contains $\SL_2(\F_p)$). In the CM case, if the prime $p$ splits in the CM
  field, then the residual image restricted to $\Gal_{\Q(\zeta_{p^k})}$
    is isomorphic to the dihedral group $D_{2(p-1)}$ and to the
    dihedral group $D_{2(p+1)}$ in the inert case, so $B_2$ can be
    taken to be the largest ramified prime of the CM field.

  Our aim is to propagate modularity from the elliptic
  curve corresponding to $\HG((1/3,-1/3),(0,0)|\z-spec)$ to our motive
  $\hgms$ along a chain of congruences modulo various primes. We
  present the argument in great detail for Case I. The other two
  cases are handled similarly, the only difference being the end point
  in the chain of congruences.
  
  For the rest of the proof, if $c \in \ZZ$, we fix a prime number
  $p>\max\{B_1,\,B_2\}$ such that $v_p(t(t-1))=0$ and $p \equiv 1 \pmod N$.  
  
  If $c \not \in \ZZ$, suppose that $1-t$ is not a square in
  $\Q(\zeta_N)$. Then
  $\Q(\sqrt{1-t})$ is a quadratic field not contained in
  $\Q(\zeta_N)$, and we impose on $p$ the conditions $v_p(t(t-1))=0$, $p \equiv 1\pmod N$ and the extra hypothesis of being
  inert in $\Q(\sqrt{1-t})/\Q$. Such primes exist by Chebotarev's density theorem
  applied to the extension $\Q(\zeta_N,\sqrt{1-t})/\Q$.

  Let $k=k(p,t)$ be as in (\ref{eq:kpt}) and set
  \[
    c'=c+1/p^k, \qquad d'=d-1/p^k, \qquad N'=Np^k,
  \]
  so $c'+d'$ is also an integer. By Theorem~\ref{thm:galois-reps} the
  field of definition of the motive $\HGM((a,b),(c',d')|\z-spec)$ is
  contained in
  \[
    K'=
    \begin{cases}
      \Q(\zeta_N)^+\cdot \Q(\zeta_{p^k})^+ & \text{ if }c \in \ZZ,\\
      \Q(\zeta_{Np^k})^+ & \text{ if }c \not \in \ZZ.
    \end{cases}
\]
The field $K'$ is a totally real number field containing $K$.
  
We claim that $\hgms$ is modular if and only if
$\HGM((a,b),(c',d')|\z-spec)$ is modular (note that the motives are
defined over different number fields).

Since the extension $K'/K$ is abelian, $\hgms$ is modular over $K$ if
and only if it is modular over $K'$ (by solvable base change, see
\cite{MR574808}) which allows us to restrict the claim to motives over $K'$.
The motive $\hgmps$ has an attached strongly compatible system of
Galois representations
  \[
    \{\rho_{\lambda}':\Gal_{K'} \to \GL_2(E_\lambda')\}_\lambda.
  \]
  Let $\id{P}$ be a prime ideal of the composite field $E \cdot E'$
  dividing $p$, let $\id{p}''=\id{P}\cap E'$ and
  $\id{p}=\id{P}\cap E$.  By Theorem~\ref{thm:congruences}, up to a
  quadratic twist, the motive $\hgms$ base changed to $K'$ is
  congruent to $\hgmps$ modulo $\id{P}$. Since taking a quadratic
  twist is an operation that preserves modularity, we can assume that
  the motives are congruent to each other, i.e.
  \[
    \overline{\rho}_{\id{p}}|_{\Gal_{K'}} \simeq \overline{\rho'}_{\id{p}''}.
  \]
   Since $p>B_1$, Theorem~\ref{thm:large-image} implies that the
  image of the residual representation $\overline{\rho}_{\id{p}}$
  contains $\SL_2(\F_p)$. The extension $K'(\zeta_p)/K$ is abelian and
  the group $\SL_2(\F_p)$ is perfect, so the image of
  $\Gal_{K'(\zeta_p)}$ also contains $\SL_2(\F_p)$. In particular, the
  restriction of $\overline{\rho}_{\id{p}}$ to $\Gal_{K'(\zeta_p)}$ is
  absolutely irreducible.  Then the claim follows from
  Theorem~\ref{thm:MLT1}.
  
 Let $\id{p}'$ be a prime ideal of $K'$ dividing $p$. Since
  $p \equiv 1 \pmod N$, the completion of $K'$ at $\id{p}'$ is $F^+$
  if $c \in \ZZ$ and $F$ if $c \not \in \ZZ$. By
  Theorem~\ref{thm:local} (and case \eqref{thm:local-a} of Remark~\ref{rem:conditions} when $c \in \ZZ$ and
  case \eqref{thm:local-b} when $c \not \in \ZZ$), the local type of
  the motive $\hgmps$ at $\id{p}'$ is dihedral given respectively by
  \begin{itemize}
  \item The induction from a ramified quadratic extension of
    $F^+$ of a character whose order is divisible by $p$, or
  \item The induction from the quadratic unramified extension of
    $F$ of a character whose order is divisible by $p$.
  \end{itemize}
  Let $S$ denote the set of prime numbers dividing $N$ (by hypothesis
  $p$ and $2$ are not in $S$). 
  Pick $q \in S$. Since
  $p \equiv 1 \pmod N$, the prime ideal $\id{p}'$ splits completely in
  $K'(\zeta_q)/K'$. This implies that if $\id{q}\mid q$ is a prime ideal of
  $E'$ (the coefficient field of $\hgmps$), then
  $\overline{\rho'}_{\id{q}}|_{\Gal_{K'(\zeta_q)}}$ is absolutely irreducible (because of the
  dihedral local type at $\id{p}'$).

  Let $\HG^{(q)}$ denote the motive
  $\HGM((\<a>_q,\<b>_q),(\<c'>_q,\<d'>_q)|\z-spec)$ (see Definition~\ref{defi:q-frac}). It follows easily
  from the definition that if $w$ is a nonzero rational
  number, $\<w>_q+\<-w>_q$ is an integer, so the motive $\HG^{(q)}$ is
  defined over the number field
  \[
    K^{(q)}=
    \begin{cases}
      \Q(\zeta_{N^{(q)}})^+\cdot \Q(\zeta_{p^k})^+ & \text{ if }c \in \ZZ,\\
      \Q(\zeta_{p^kN^{(q)}})^+ \subset K'   & \text{ if }c \not \in \ZZ.
    \end{cases}
    \]
    where
  $N^{(q)}:=Nq^{-v_q(N)}$ (the prime to $q$ part of $N$).

  Let
  $\{\rho_\lambda^{(q)}:\Gal_{K^{(q)}} \to
  \GL_2(E^{(q)}_\lambda)\}_\lambda$ denote the strongly compatible
  system of Galois representations of $\Gal_{K^{(q)}}$ attached to
  $\HG^{(q)}$. Let $\id{Q}$ be a prime ideal of $E^{(q)}$ dividing $q$. By
  Theorem~\ref{thm:congruences}, up to a quadratic twist,
  \[
    \overline{\rho}_{\id{q}}' \simeq
    \overline{\rho}^{(q)}_{\id{Q}}|_{\Gal_{K'}}.
  \]
  Then Theorem~\ref{thm:MLT1} implies that $\hgmps$ is modular if and
  only if $\HG^{(q)}$ is modular over $K'$, which again by abelian base
  change and automorphic induction (see \cite{MR2903769}) is
  equivalent to $\HG^{(q)}$  being modular over $K^{(q)}$.

  Applying the same process inductively to each prime number $q \in S$, we obtain
  a chain of congruences between the motives $\hgmps$ and
  $\HG_p:=\HGM((0,0),(\frac{1}{p^k},-\frac{1}{p^k})|\z-spec)$, with the
  property that at each congruence modularity is preserved. Indeed, each motive in the chain is of the form
  $\HGM((a'',b''),(c''+\frac{1}{p^k},d''-\frac{1}{p^k})|\z-spec)$,
  where the least common denominator of $a'',b'',c'',d''$ divides $N$,
  so Theorem~\ref{thm:local}
  applies to it over its field of definition, and the local type at
  primes above $p$ ensures irreducibility at each step. Hence it
  is enough to prove modularity of the motive $\HG_p$ defined over the
  totally real field $M=\Q(\zeta_{p^k})^+$. Let $\{\rho_\lambda:\Gal_M \to \GL_2(E_\lambda)\}_\lambda$ denote
  the strongly compatible system of Galois representations attached to $\HGM_p$. Let
  $\id{q}_3$ be a prime ideal of $E$ dividing $3$. 
  
  We define the auxiliary motive
  \[
    \HG_{3,p}:=\HGM\left(\left(\frac{1}{3},-\frac{1}{3}\right),\left(\frac{1}{p^k},-\frac{1}{p^k}\right)|\z-spec\right),
  \]
  also defined over $M$ and let $\widetilde{E}$ denote its coefficient
  field. Let
  $\{{\varrho}_\lambda:\Gal_M \to \GL_2(\widetilde{E}_\lambda)\}_\lambda$
  denote its strongly compatible system of Galois representations. Let
  $\widetilde{\id{q}}_3$ be a prime ideal of $\widetilde{E}$ dividing $3$.  Then by
  Theorem~\ref{thm:congruences}, up to a quadratic twist,
  \[
    \overline{\rho}_{\id{q}_3} \simeq \overline{{\varrho}}_{{\widetilde{\id{q}}}_3}.
  \]
By Theorem~\ref{thm:MLT1} (thanks to our dihedral type at primes
dividing $p$) it is enough to prove modularity of $\HG_{3,p}$. Let
$\widetilde{\id{p}}$ be a prime ideal of $\widetilde{E}$ dividing
$p$. By Theorem~\ref{thm:congruences}, up to a quadratic twist, the
motive $\HG_{3,p}$ is congruent modulo $\widetilde{\id{p}}$ to the
rational motive $\HGM((1/3,-1/3),(0,0)|\z-spec)$, corresponding to the
elliptic curve $\bfE$.  Since $p>B_2$, the representation
$\overline{\rho}_{\bfE,p}$ is absolutely irreducible when restricted
to $\Gal_{\Q(\zeta_{p^k})}=\Gal_{M(\zeta_p)}$. The curve $\bfE$ is
modular by \cite{MR1839918}, hence modular over $M$ by solvable base
change \cite{MR574808}, so Theorem~\ref{thm:MLT1} implies the
modularity of $\HG_{3,p}$, proving the statement.

   \textbf{Case II:} In this case, $v_2(a)=-1$, and the proof proceeds in the same way by
  taking $S$ to be the set of odd primes dividing $N$ and $B_2$ the bound for Legendre's elliptic curve $y^ 2=x(x-1)(1-tx)$. After eliminating all primes in $S$ by walking through a chain
  of congruences, we end up at a congruence with the motive
  $\HG((\frac{1}{2},\frac{1}{2}),(\frac{1}{p^k},-\frac{1}{p^k})|\z-spec)$, which is congruent modulo a prime dividing $p$ to the Legendre's rational elliptic
  curve.

  Suppose that $v_2(a) =-1$ and $v_2(c)\ge0$ and $1-t$ is a square but
  $-t$ is not a square. Then instead of considering the motive
  $\HG((a,b),(c,d)|t)$ we consider the motive
  $\HG((-c+1/2,-d+1/2),(-a+1/2,-b+1/2)|1/t)$, isogenous to a quadratic
  twist of our motive (by \eqref{symmetry} and \eqref{twisting}). This
  motive has first entries with valuation $-1$ and last entries with
  valuation $0$, so it satisfies the hypotheses of the previous proof if
  $1-1/t = (t-1)/t$ is not a square, which (since we are assuming that
  $1-t$ is a square) is equivalent to $-t$ being a non-square.

  \textbf{Case III:} In this case, $v_2(a)=-2$ and the proof works
  similarly to the one in Case II, taking $B_2$ to be the constant for the elliptic curve $y^ 2+xy=x^ 3+\frac{t}{64}x$. The chain of congruences ends with
   the motive $\HGM((\frac{1}{4},-\frac{1}{4}),(\frac{1}{p^k},-\frac{1}{p^k})|\z-spec)$.
\end{proof}

\begin{remark}
\label{rem:proof-Serre-conjecture} If $v_2(a)=v_2(c)=-2$, we can use the same strategy and link the motive $\HGM((a,b),(c,d)|t)$ to the hypergeometric motive $\HGM((\frac{1}{12},-\frac{1}{12}),(\frac{1}{4},-\frac{1}{4})|t)$, defined over $\Q(\sqrt{3})$. In \cite{dembele2026serremodularityrealquadratic} Serre's conjecture is proved for this field, so the ending motive is modular (even when it has genus 2). Similarly, if $v_2(a)=-3$ and $v_2(c)=s\ge -2$, we take as ending motive $\HGM((\frac{1}{8},-\frac{1}{8}),(2^s,-2^s)|t)$ which is defined over $\Q(\sqrt{2})$.
\end{remark}

\begin{thmB}[Base Change]
  Let $L$ be a totally real number field. Under the hypotheses of Theorem~\ref{thm:thmA}, replacing $\Q(\zeta_N)$ in~\textup{(2)-(3)} by $L(\zeta_N)$, the base change of $\Hpar{a,b}{c,d}{t}$ to $K\cdot L$ is modular.
\end{thmB}
\begin{proof}
  The proof follows the same strategy as the proof of
  Theorem~\ref{thm:thmA}. Let $K\subset\Q(\zeta_N)^+$ be the field of
  definition of $\hgms$ and let $K_L:=K\cdot L$, a totally
  real number field. 
  The restriction to $\Gal_{K_L}$ of the
  compatible system of $\hgms$ is irreducible (since $K_L$ is totally real). If it is dihedral (i.e.\ has complex
  multiplication) it is modular.
  Otherwise, the proof follows mutatis mutandis the one of
  Theorem~\ref{thm:thmA}, replacing each field $M$ appearing there by
  $M\cdot L$, with the following observations:
  \begin{itemize}
  
  \item The auxiliary prime $p$ is chosen in the same way as before,
    but satisfying that it is unramified in $L(\zeta_N)/\Q$ and that there is a prime ideal $\id{P}$ of $L(\zeta_N)$ dividing it with inertial degree $1$. In cases (2) and (3) we furthermore impose the condition that $\id{P}$ is inert in $L(\zeta_N,\sqrt{1-t})/L(\zeta_N)$. By Chebotarev's density theorem such primes have positive density. Then $L(\zeta_N)_{\id{P}}=\QQ_p$, with $p\equiv 1 \pmod N$, and $1-t$ is not a square in it.
  \item If two Galois representations of $\Gal_K$ are
    congruent modulo a prime ideal $\id{p}$ and $M/K$ is a finite
    extension, then they are also congruent modulo $\id{p}$ when
    restricted to $\Gal_M$.
  \item The dihedral local type at prime ideals dividing $p$ not only
    provides irreducible residual image of the congruences, but also
    of their restrictions to the composita with $L$, and Theorem~\ref{thm:local} applies as
    before.
  \item The fields $K'\cdot L$ and $K^{(q)}\cdot L$ are totally real,
    and the extensions $K'\cdot L/K_L$ and
    $K'\cdot L/K^{(q)}\cdot L$ are abelian, so
    Theorem~\ref{thm:MLT1} and solvable base change apply as in the
    proof of Theorem~\ref{thm:thmA}.
  \item The rational elliptic curve $\bfE$ is modular over the totally
    real field $L\cdot\Q(\zeta_{p^k})^+$ by
    \cite[Theorem 1.2]{MR3394612}.
  \end{itemize}
\end{proof}

Before proving Theorem~\ref{thm:thmC}, let us state the following result whose proof follows the lines of the proof of Theorem~\ref{thm:thmA}.

\begin{thm}Let $q,r$ be two distinct odd primes. Let
  $\z-spec \in \Q \setminus \Texc$. Then the motives $\HGM((\frac{1}{r},-\frac{1}{r}),(\frac{1}{q},-\frac{1}{q})|t)$ and $\HGM((\frac{1}{2r},-\frac{1}{2r}),(\frac{1}{q},-\frac{1}{q})|t)$ are modular.
\label{thm:auxiliary-mod}
\end{thm}
\begin{proof}
  Up to Galois conjugation, using \eqref{symmetry} and \eqref{twisting} we can (and
  will) assume that $t<1$.  Let $\HGM$ denote any of the two motives appearing in the
  statement. If $1-t$ is not a square in $\Q(\zeta_{qr})$, the result
  follows from Theorem~\ref{thm:thmA}. Assume then that
  $\sqrt{1-t} \in \Q(\zeta_{qr})$.
  
  By Theorem~\ref{thm:galois-reps} the
  motive $\HGM$ is defined over
  $K:=\Q(\zeta_q)^+\cdot \Q(\zeta_r)^+$. As in the proof of
  Theorem~\ref{thm:thmA}, we can assume that its strongly compatible
  system of Galois representations is not dihedral, and we let $B_1$
  be the bound of Theorem~\ref{thm:large-image}.

  Define the following two elements of
   $\Gal(\Q(\zeta_{qr})/\Q)$ that generate $\Gal(\Q(\zeta_{qr})/K)$
  \[
    \tau_q(\zeta_q)=\zeta_q^{-1},\quad \tau_q(\zeta_r)=\zeta_r,\qquad
    \tau_r(\zeta_q)=\zeta_q,\quad \tau_r(\zeta_r)=\zeta_r^{-1}.
  \]
  Note that $\tau_q\tau_r$ is complex conjugation. 
  Since $t<1$, the number $\sqrt{1-t}$ is real,
  so it is fixed by $\tau_q\tau_r$, and then
  $\tau_q(\sqrt{1-t})=\tau_r(\sqrt{1-t})$. Consider the following two cases:
  \begin{enumerate}
    \renewcommand{\labelenumi}{(\Roman{enumi})}
  \item $\tau_q(\sqrt{1-t})=\tau_r(\sqrt{1-t})=\sqrt{1-t}$,
  \item $\tau_q(\sqrt{1-t})=\tau_r(\sqrt{1-t})=-\sqrt{1-t}$.
  \end{enumerate}
  By Chebotarev's density theorem there exist infinitely many prime
  numbers whose Frobenius element in $\Gal(\Q(\zeta_{qr})/\Q)$ equals
  $\tau_q$, respectively $\tau_r$. Fix one prime $p$ whose Frobenius equals $\tau_q$
  in case (I) and $\tau_r$ in case (II) satisfying $p \ge 5$, $p>B_1$
  and $v_p(t(t-1))=0$. Then, the chosen $p$ satisfies, in each case respectively 
  \begin{enumerate}
    \renewcommand{\labelenumi}{(\Roman{enumi})}
  \item $p\equiv -1 \pmod q$, $p \equiv 1 \pmod r$ and $1-t$ is a
    square in $\Q_p$,
  \item $p \equiv 1 \pmod q$, $p\equiv -1 \pmod r$ and $1-t$ is not a
    square in $\Q_p$.
  \end{enumerate}
  Let $k=k(p,t)$ be as in \eqref{eq:kpt}, let $c=\frac{1}{q}+\frac{1}{p^k}$ and
  let
  \[
    \HGM_1:=\HGM((a,-a),(c,-c)|\z-spec),
  \]
  where $a$ is one of $\frac{1}{r}$ or $\frac{1}{2r}$.  The motive
  $\HGM_1$ is defined over
  $K_1:=\Q(\zeta_r)^+\cdot \Q(\zeta_{qp^k})^+$. Since $p>B_1$, the
  argument given in the first step of the proof of
  Theorem~\ref{thm:thmA} proves that $\HGM$ is modular if and only if
  $\HGM_1$ is modular. 
Let $E$ denote the coefficient
  field of the motive $\HGM_1$. 
  
  To prove modularity of  $\HGM_1$ we distinguish between the two different previous cases. 

\vspace{2pt}

\textbf{Case (I)}. In this case, the dihedral prime above $p$ allows us to follow
the strategy of Theorem~\ref{thm:thmA}. 
Let $\id{r}$ be a prime ideal of
  $E$ dividing $r$.
\vspace{2pt}

 \noindent{\bf Claim:} The residual Galois representation $\overline{\rho}_{\id{r}}$ attached to the motive $\HGM_1$ is absolutely irreducible when restricted to $\Gal_{K_1(\zeta_r)}$.

  \vspace{2pt}

 We will now prove the claim. Let
$M:=K_1(\zeta_r)=\Q(\zeta_r)\cdot \Q(\zeta_{qp^k})^+$ and let $\id{P}$
be a prime ideal of $M$ dividing $p$. Since
  $F/\Q_p$ is totally ramified, there exists $\sigma\in\Gal_{\Q_p}$ whose
  restriction to $\Q_p^{\mathrm{ur}}$ is the Frobenius automorphism
  and such that $\sigma(\zeta_{p^k})=\zeta_{p^k}^{-1}$. Since
  $p\equiv 1 \pmod r$ and $p \equiv -1 \pmod q$, the element $\sigma$ fixes
  the $r$-th roots of unity and sends every $qp^k$-th root of unity to
  its inverse, so $\sigma \in \Gal_{M_{\id{P}}}$. Moreover
  $\varepsilon_F(\sigma)=-1$, and $\varepsilon_t(\sigma)=1$ because
  $\sqrt{1-t}\in \Q_p$. By Theorem~\ref{thm:local}, the residual
  representations of $\HGM_1$ modulo the prime ideals dividing $r$ are
  absolutely irreducible when restricted to $\Gal_{M}$, proving the claim.

\vspace{2pt}
  Since $a \sim_r 0$ or $\frac 12$, Theorem~\ref{thm:congruences} implies that, up to a quadratic twist,
  $\HGM_1$ is congruent modulo $\id{r}$ to $\HGM((0,0),(c,-c)|t)$,
  respectively $\HGM((\frac{1}{2},\frac{1}{2}),(c,-c)|t)$.
  The claim and Theorem~\ref{thm:MLT1} imply that $\HGM_1$ is
  modular if and only if $\HGM((0,0),(c,-c)|t)$ or
  $\HGM((\frac{1}{2},\frac{1}{2}),(c,-c)|t)$ is modular, whose
  modularity follows from Theorem~\ref{thm:thmA}, case (1).

\vspace{2pt}

  \textbf{Case (II):} In this case we first remove the prime $q$. Let $\id{q}$ be a prime ideal of
  $E$ dividing $q$.

\vspace{2pt}

 \noindent{\bf Claim:} The residual Galois representation $\overline{\rho}_{\id{q}}$ attached to the motive $\HGM_1$ is absolutely irreducible when restricted to $\Gal_{K_1(\zeta_q)}$.

 We will now prove the claim. Let $M:=K_1(\zeta_q)$ and let $\id{P}$ be a prime ideal of $M$
 dividing $p$.  Let $\sigma\in\Gal_{\Q_p}$ be an element whose
 restriction to $\Q_p^{\mathrm{ur}}$ is the Frobenius automorphism and
 such that $\sigma(\zeta_{p^k})=\zeta_{p^k}$. Since
 $p\equiv -1 \pmod r$ and $p \equiv 1 \pmod q$, the element $\sigma$
 fixes the $qp^k$-th roots of unity and sends every $r$-th root of
 unity to its inverse, so $\sigma \in \Gal_{M_{\id{P}}}$. Moreover
 $\varepsilon_F(\sigma)=1$, and $\varepsilon_t(\sigma)=-1$ because $\sqrt{1-t}\not\in \Q_p$ so the claim follows from 
 Theorem~\ref{thm:local}, as in the previous case.

 Let
  \[
    \HGM_2:=\HGM((a,-a),(\tfrac{1}{p^k},-\tfrac{1}{p^k})|\z-spec).
  \]
  The motive $\HGM_2$ is defined over
  $K_2:=\Q(\zeta_r)^+\cdot\Q(\zeta_{p^k})^+$.
  Since $c \sim_q \frac 1{p^k}$, Theorem~\ref{thm:congruences} implies that, up to a quadratic twist,
  $\HGM_1$ is congruent modulo $\id{q}$ to the base change of $\HGM_2$
  to $K_1$.
  The claim and
  Theorem~\ref{thm:MLT1} imply that the motive $\HGM_1$ is modular if
  and only if $\HGM_2$ is modular. 
  
  By Remark~\ref{rem:conditions}~\eqref{thm:local-a},
  Theorem~\ref{thm:local} implies
  that the residual representations of $\HGM_2$ modulo the prime
  ideals dividing $r$ are absolutely irreducible when restricted to
  $\Gal_{K_2(\zeta_r)}$. By Theorem~\ref{thm:congruences}, modulo a
  prime dividing $r$ the motive $\HGM_2$ is congruent to
  $\HGM((0,0),(\frac{1}{p^k},-\frac{1}{p^k})|t)$ or
  $\HGM((\frac{1}{2},\frac{1}{2}),(\frac{1}{p^k},-\frac{1}{p^k})|t)$,
  which is modular by Theorem~\ref{thm:thmA}. Hence $\HGM_2$ is
  modular by Theorem~\ref{thm:MLT1}.
\end{proof}

\begin{thmC}
For every signature $(q,p,r)$, at least one of the Frey motives in Table~\ref{tab:frey} is modular. Furthermore, for cases in line~\textup{(2)} and~\textup{(5)} of Table~\ref{tab:frey} both Frey motives are.
\end{thmC}
\begin{proof}
  Let $(q,p,r)$ be a signature in any of the cases (1)--(5) of
  Table~\ref{tab:frey}. The Frey motives listed there are the ones
  considered in \cite[Definition 1.1]{GP}, where in case (3) the prime
  $r$ is odd and $s\in\F_r^\times$ (with $s\neq\pm1$ for the first
  motive), and in case (4) the prime $r$ is odd. If $(a,b,c)$ is a
  non-trivial primitive solution to \eqref{eq:gen-Fermat}, they are
  evaluated at $\z-spec=-\frac{a^q}{c^r}$. It is easy to see that
  $\z-spec \in \Q\setminus\Texc$.

  In cases (1) and (2), all the Frey motives satisfy condition (1) of
  Theorem~\ref{thm:thmA}, so they are modular.

  In case (3) we can only prove modularity for
  $\HGM((\frac{1}{2r},-\frac{1}{2r}),(\frac{s}{r},-\frac{s}{r})|\z-spec)$.
  When $r=3$, the motive
  $\HGM((\frac{1}{6},-\frac{1}{6}),(\frac{1}{3},-\frac{1}{3})|\z-spec)$
  is a rational elliptic curve (see Table~\ref{table:ell-curve}), which is
  modular by \cite{MR1839918}. When $r \ge 5$, the motive
  $\HGM((\frac{1}{2r},-\frac{1}{2r}),(\frac{s}{r},-\frac{s}{r})|\z-spec)$
  is modular by \cite[Theorem 5.6]{GP}. 
  
In case (4) if $r=3$, by
  \eqref{symmetry} the motive is isogenous to the rational motive
  $\HGM((\frac{1}{4},-\frac{1}{4}),(\frac{1}{3},-\frac{1}{3})|\z-spec^{-1})$
  of Table~\ref{table:ell-curve}, which is modular by
  \cite{MR1839918}. If $r\ge 7$ the motive is modular by
  \cite[Theorem 6.1]{GP}. 
  If $r=5$
  the motive is defined over $\Q(\sqrt{5})$, so its modularity follows
  from Serre's conjecture over this field (proved in \cite{dembele2026serremodularityrealquadratic} assuming the generalized Riemann hypothesis).

Finally, in case (5), both Frey motives are modular by Theorem~\ref{thm:auxiliary-mod}.

Hence at least one of the Frey motives is modular in every case,
  and both of them are in case (2) and in case (5).
\end{proof}

\bibliographystyle{plain}
\bibliography{biblio}

\end{document}